\documentclass{article}

\usepackage{amssymb}

\usepackage{graphicx}

\usepackage{amsthm}

\newtheorem{theorem}{Theorem}[section]
\newtheorem{lemma}[theorem]{Lemma}
\newtheorem{corollary}[theorem]{Corollary}

\newtheorem{definition}[theorem]{Definition}

\newtheorem{remark}[theorem]{Remark}

\usepackage{mathrsfs}

\newcommand\dd{{\mathop{}\!\mathrm{d}}}

\newcommand\argmin{\mathop{\mathrm{argmin}}}

\newtheorem{proposition}[theorem]{Proposition}

\newcommand\diag{\mathop{\mathrm{diag}}}

\newcommand\llangle\langle
\newcommand\rrangle\rangle

\usepackage{amsmath}
\usepackage{multirow}
\usepackage{algorithm}
\usepackage{amsrefs}
\usepackage{color}

\usepackage{silence}
\numberwithin{equation}{section}

\title{Resolving logarithmic singularities in structurally symmetric
multi-component Cahn--Hilliard equations: An alternating direction method of
multipliers approach}

\author{Ruo Li\thanks{CAPT, LMAM and School of Mathematical Sciences, Peking University, Beijing 100871, China; and Chongqing Research Institute of Big Data, Peking
University, Chongqing 401121, China. Email: rli@math.pku.edu.cn.}, Shengtong Liang\thanks{School of Mathematical Sciences, Peking University, Beijing 100871, China. Email: liangshengtong@pku.edu.cn.}, Xin Liu\thanks{State Key Laboratory of Mathematical Sciences, Academy of Mathematics and Systems Science, Chinese Academy of Sciences, Beijing 100190, China, and School of Mathematical Sciences, University of Chinese Academy of Sciences, Beijing 100049, China. Email: liuxin@lsec.cc.ac.cn.}, Zhonghua Qiao\thanks{Department of Applied Mathematics and Research Institute for Smart Energy, The Hong Kong Polytechnic University, Hung Hom, Kowloon, Hong Kong. Email: zhonghua.qiao@polyu.edu.hk.}}

\begin{document}

\maketitle

\begin{abstract}
Structurally symmetric multi-component Cahn--Hilliard equations with the
Flory--Huggins potential model phase separation under the Gibbs simplex
constraint. Logarithmic singularities ensure positivity of the order
parameters, but make structure-preserving time discretizations difficult to
solve. First-order convex splitting preserves the original free energy and is
uniquely solvable for any time step size, yet each step requires a coupled
singular nonlinear system whose cost grows rapidly with the number of
components.
The convex-splitting update is reformulated as a strictly convex minimization
problem and solved by an alternating direction method of multipliers (ADMM).
A tailored splitting decouples global linear operators from a pointwise simplex
proximal for the logarithmic entropy, at a local cost linear in the number of
components. Numerical solutions remain strictly positive without truncation
or exterior regularization.
A linear convergence rate is established for the ADMM iteration for any time
step size on a fixed mesh. Numerical experiments confirm the predicted rates,
temporal accuracy, positivity, and scalability with the number of components.
\end{abstract}

\section{Introduction}

Phase separation is a basic organizing process in materials science. In binary
alloys, a quench into the unstable region of the phase diagram produces
spinodal decomposition: a conserved composition field develops a characteristic
wavelength and then coarsens, while the total amount of each species is
preserved. Cahn and Hilliard derived the corresponding free energy by expanding
the local density in the composition and its gradients
\cite{cahn1958free}, and Cahn's linear theory identified the fastest-growing
mode that sets the early morphology \cite{cahn1961spinodal}. The resulting
evolution is the Cahn--Hilliard equation, a gradient flow of that energy in
an $H^{-1}$ metric. The same conserved mechanism appears in polymer
mixtures, where light scattering and real-space imaging have long been used to
identify the binodal and spinodal, the early wavelength, and the later
bicontinuous network \cites{bates1991, jinnai1995}. The logarithmic mixing entropy of
Flory and Huggins, originally introduced to fit polymer-solution thermodynamics
\cites{huggins1941, flory1942}, is the bulk energy that makes those phase
diagrams quantitative. The singularity at vanishing concentration records
that a mole fraction cannot become negative \cite{doi2013soft}. For long chains the gradient penalty and the
early-stage kinetics are further modified by connectivity
\cite{degennes1980}, but the thermodynamic barrier remains the same.

Industrial mixtures are rarely binary. Nonsolvent-induced phase separation in
membrane casting is already a ternary process---polymer, solvent, and
nonsolvent---and the dense skin versus porous support of an asymmetric filter
cannot be captured by a two-component model \cite{zhou2006nips}. Homopolymer
blends with comparable degrees of polymerization lead naturally to a
structurally symmetric free energy, in which every component sees the same
interfacial operator and the same bulk potential
\cites{fraaije1993dynamic, maurits1997mesoscopic, yang2016linear}. In this
setting, $M$ order parameters $u_m=u_m(x,t)$ on a spatial domain
$\Omega\subset\mathbb{R}^d$ are constrained to the Gibbs simplex
$\sum_{m=1}^M u_m=1$ with $u_m>0$, and the energy takes the form
\begin{equation}
\label{eq:total-energy}
\mathcal{E}[u_1, \dots, u_M] = \sum_{m=1}^M \Biggl(
\frac{\epsilon^2}{2}\int_{\Omega}|\nabla u_m|^2\,\dd x
+ \int_{\Omega} F(u_m) \,\dd x \Biggr),
\end{equation}
where $\epsilon>0$ is an interfacial parameter. Hierarchies of consistent
$n$-component Cahn--Hilliard systems have been developed to keep the simplex
constraint compatible with pairwise surface tensions
\cite{boyer2014hierarchy}. Imposing the unit-sum constraint by a Lagrange
multiplier yields the structurally symmetric Cahn--Hilliard evolution
\begin{equation}
\label{eq:abstract-evol}
\frac{\partial u_m}{\partial t}
= \Delta\Biggl(
-\epsilon^2\Delta u_m + f(u_m)
- \frac{1}{M}\sum_{s=1}^M f(u_s)\Biggr),
\quad m=1,\dots,M,
\end{equation}
where $f=F'$. Each component conserves its spatial mean. Coupling the same
energy to incompressible flow produces Model~H and changes coarsening
exponents and membrane morphology. A concentration-dependent mobility changes
the time scale of Ostwald ripening. The same conserved simplex structure
describes morphology in organic photovoltaics \cite{wodo2012modeling}.
Lithium intercalation in a battery electrode is a Cahn--Hilliard equation
whose bulk energy is the regular-solution logarithm
\cite{singh2008intercalation}. Pitting models combine a phase-field free
energy for the metal--electrolyte interface with transport of the dissolved
ions \cites{mai2016pitting, ansari2018pitting}. Flow coupling and a degenerate
mobility change the linear block, so both stay outside the analysis below.
Each of them still has to solve a logarithmic proximal on the simplex.
With constant mobility the evolution
remains \eqref{eq:abstract-evol}, and this is already enough to isolate that
proximal. The rest of the article asks how to advance the flow
when $F$ is logarithmic. The singularity keeps continuous solutions inside
the simplex. After discretization, every energy-stable step is a coupled
nonlinear system on that simplex, and the coupling grows with $M$.

The Flory--Huggins density
\begin{equation}
\label{eq:flory-huggins}
F_{\rm FH}(u) = \theta u \log u + \frac{\theta_0}{2} u(1-u)
\end{equation}
is used throughout. Under the simplex constraint, the linear part of the
interaction is absorbed by the multiplier and may be dropped. The logarithm
forces continuous solutions to remain positive; together with the unit-sum
condition each component then stays strictly below one. Continuous positivity
for the logarithmic equation is classical
\cites{debussche1995, abels2007convergence, cherfils2011cahn}. A polynomial double
well approximates this entropy while every concentration stays away from the
pure phases. For that polynomial problem, a higher-order consistency analysis
supplies a uniform maximum-norm bound on the numerical solution
\cite{liqiao2021consistency}. The stabilization constant of the corresponding
linear scheme then carries a logarithmic correction taken from the $H^1$
energy \cite{li2016stabilization}. The logarithm in \eqref{eq:flory-huggins}
keeps a concentration inside the simplex, so it is placed in the implicit
part of the splitting. An explicit evaluation is undefined once an iterate
leaves $(0,1)$. Energy-stable schemes that keep the
original free energy and strictly positive compositions are therefore substantially more
demanding than for a polynomial double well.
The difficulty grows with $M$ through the pointwise simplex coupling.
Foundational numerical analysis of the scalar logarithmic Cahn--Hilliard
equation already records this obstruction \cites{copetti1992numerical,
elliott1991generalised}. Most existing computations with Flory--Huggins-type
singular bulk potentials for classical multi-component models remain ternary
\cites{jeong2016practical, lee2019constrained, multicomponent2024cascading}.
The present work stays with the structurally symmetric class
\eqref{eq:total-energy}--\eqref{eq:abstract-evol}, for which the local Hessian
of the logarithmic proximal retains an arrowhead structure and a Newton step
of cost $\mathcal{O}(M)$. For a general nonsymmetric interaction matrix that
arrowhead structure is lost, though the same splitting remains applicable at
dense local cost $\mathcal{O}(M^3)$, which is negligible for small $M$
(Remark~\ref{rem:nonsymmetric_local}).

To avoid the severe time-step restriction of explicit schemes, a large
literature has developed on structure-preserving discretizations of
\eqref{eq:abstract-evol}. Convex--concave splitting \cite{eyre1998unconditionally} and
stabilized semi-implicit methods \cite{shen2010numerical} produce
unconditionally energy-stable updates. Auxiliary-variable approaches such as
IEQ \cite{yang2016linear} and SAV \cite{shen2018scalar} go further and yield
linear systems with constant coefficients, which is attractive when
throughput is the main concern. For logarithmic entropies those linear methods dissipate a modified energy.
The original Flory--Huggins functional has to be kept by a different
splitting, and so does membership of the iterates in the simplex.
Convex splitting is adopted here because it dissipates the original energy and,
combined with the entropic barrier, gives a natural route to positivity
\cite{chen2019positivity}. The analysis is carried out for the first-order
scheme.

Convex splitting produces a uniquely solvable update, but each step requires a
coupled singular nonlinear system. For scalar Flory--Huggins Cahn--Hilliard
equations, linearized multigrid strategies that extend the logarithm outside a
truncated interval, and preconditioned steepest descent methods
\cite{diegel2025convergence}, typically (a)~rely on the strict separation
property, (b)~require sufficiently small temporal or spatial steps, at odds
with the unconditional solvability of convex splitting, and (c)~need not keep
iterates intrinsically admissible once the singularity is regularized or
extended. For classical multi-component models the existing computations use
coupled Newton solvers and are demonstrated mainly for ternary systems
\cites{jeong2016practical, lee2019constrained, multicomponent2024cascading}:
the cost per grid point grows rapidly with $M$, and near-singularity
regularization is sometimes introduced in practice \cite{jeong2016practical}.
Nonsmooth Schur--Newton multigrid treats the Gibbs simplex without
regularization \cite{graeser2015nsnmg}. The arrowhead Hessian of the
structurally symmetric class is left unused there. Recent ADMM solvers close much of
the scalar gap by treating the logarithm through a scalar proximal update
without artificial regularization \cite{li2025overcoming}, yet they do not
extend to a general $M$-component symmetric mixture with pointwise simplex
coupling. In summary, within the structurally symmetric Flory--Huggins
Cahn--Hilliard class considered here, we know of no method that
simultaneously provides (a)~a first-order convex-splitting update for the
original free energy, (b)~an ADMM splitting whose local nonlinear cost is
$\mathcal{O}(M)$ per Newton step at each grid point, with all components
strictly positive and without truncation, and (c)~global ADMM convergence
together with a linear rate for every time step size on a fixed spatial mesh.
This article constructs a solver for that combination and states where the
convergence theory depends on the mesh.

The method developed below is an ADMM solver. Convex splitting has already
fixed the update as a convex minimization. ADMM matches that minimization.
The smooth piece is a linear spatial block, and the nonsmooth piece is a
pointwise logarithmic proximal, kept in its original form.
The iteration decouples global spatial operators from local singular
nonlinearities. The local nonlinear subproblem
is solved by a Lagrange--Newton method with Armijo line search; accepted
iterates remain strictly positive. Exploiting the arrowhead structure of the
KKT system at each grid point, the local linear-algebra cost is reduced from
$\mathcal{O}(M^3)$ to $\mathcal{O}(M)$ per Newton step. Relative to the scalar
ADMM framework of \cite{li2025overcoming}, the principal new ingredient is
this constrained multi-component proximal. After spatial discretization,
strong convexity of the discrete linear subproblem yields global convergence
and a linear rate for every time step size on a fixed mesh. Because the
continuous metric $(-\Delta)^{-1}$ is only positive definite, not strongly so,
the contraction factor depends on the mesh size and is not mesh-uniform. In
the splitting used here, the simplex constraint and the logarithm remain at
the grid point, while the spatial coupling remains a constant-coefficient
linear solve, so the number of components enters only the local linear
algebra. The contributions may be summarized as follows.
(a)~The first-order convex-splitting update is reformulated as a strictly
convex minimization problem and solved by ADMM, with a pointwise simplex
proximal of local cost $\mathcal{O}(M)$.
(b)~Global convergence and a linear rate are proved for any time step size on
a fixed mesh, without a Lipschitz assumption on $f_c$. The argument does not
separate the two-dimensional and three-dimensional cases. The scalar proximal
is treated in \cite{li2025overcoming}. The new term is the simplex coupling.
(c)~The solver is demonstrated through linear-rate and temporal accuracy tests,
two- and three-dimensional coarsening, a near-singular stress test, and an
$M$-scalability study.

The remainder of the paper is organized as follows. Section~\ref{sec:review}
establishes the continuous model, the first-order convex-splitting scheme, and
its equivalence to a strictly convex optimization problem after spatial
discretization.
Section~\ref{sec:model} presents the ADMM formulation and the
$\mathcal{O}(M)$ local Newton solver.
Section~\ref{sec:convergence} analyzes bound preservation, global
convergence, and the linear rate, together with the mesh dependence of the
contraction.
Section~\ref{sec:num} reports numerical experiments. Concluding remarks are
given in Section~\ref{sec:conclusion}.

\section{Model and first-order convex-splitting scheme}
\label{sec:review}

In this section we introduce the structurally symmetric multi-component
Cahn--Hilliard equation with Flory--Huggins bulk energy, its first-order
convex-splitting time discretization, and---after spatial discretization---the
equivalent strictly convex minimization problem.

\subsection{Continuous model}
\label{subsec:continuous_model}

Let $u_1,\dots,u_M$ be order parameters on a spatial domain
$\Omega\subset\mathbb{R}^d$ ($d=2,3$), subject to the Gibbs simplex constraint
\begin{equation}
    \mathcal{S} = \bigl\{(u_1,\dots,u_M)\in\mathbb{R}^M:\ 
    u_m>0,\ \sum_{m=1}^M u_m=1\bigr\}.
\end{equation}
We call $\mathcal{S}$ the open simplex: the set of strictly positive
compositions on the hyperplane $\sum_{m=1}^M u_m=1$. Minimizations below are
posed on closed affine sets defined by equalities, and their minimizers lie
in $\mathcal{S}$.
The free energy of the structurally symmetric system is
\begin{equation}
\label{eq:total_energy}
    \mathcal{E}[u_1,\dots,u_M]
    = \sum_{m=1}^M \Biggl(
    \frac{\epsilon^2}{2}\int_{\Omega}|\nabla u_m|^2\,\dd x
    + \int_{\Omega} F(u_m)\,\dd x
    \Biggr),
\end{equation}
where $\epsilon>0$ is an interfacial parameter. We work throughout with
periodic boundary conditions, so that
$\frac12\langle u_m,-\epsilon^2\Delta u_m\rangle
=\frac{\epsilon^2}{2}\int_{\Omega}|\nabla u_m|^2\,\dd x$
and $\langle\cdot,\cdot\rangle$ denotes the $L^2$ inner product.

The physical Flory--Huggins density is
\begin{equation}
\label{eq:FH_physical}
    F_{\mathrm{phys}}(u)
    = \theta u\log u + \frac{\theta_0}{2}u(1-u),
\end{equation}
with positive parameters $\theta$ and $\theta_0$. Under the simplex constraint,
the linear part of the interaction reduces to a global constant absorbed by the
Lagrange multiplier and may be dropped without changing the dynamics. The
effective potential
\begin{equation}
\label{eq:FH_potential}
    F(u) = \theta u\log u - \frac{\theta_0}{2}u^2
\end{equation}
is used in all subsequent analysis and discretizations. We do not prove
continuous well-posedness; when deriving the scheme we work under the standing
assumption of smooth positive solutions of the continuous problem.

The Cahn--Hilliard dynamics associated with \eqref{eq:total_energy} is
\eqref{eq:abstract-evol}. Equivalently, on the mean-zero subspace,
\begin{equation}
\label{eq:CH_metric_form}
    (-\Delta)^{-1}\frac{\partial u_m}{\partial t}
    -\epsilon^2\Delta u_m + f(u_m)
    - \frac{1}{M}\sum_{s=1}^M f(u_s)
    = 0,
\end{equation}
Here $(-\Delta)^{-1}$ denotes the inverse of $-\Delta$ on the mean-zero
subspace: under periodic boundary conditions the kernel of $-\Delta$ consists
of the constants and $-\Delta$ is positive definite on the orthogonal
complement, so the inverse is well-defined and positive definite there; each
component conserves its spatial mean, and hence $\partial_t u_m$ lies in that
subspace.

\subsection{First-order convex splitting}
\label{subsec:convex_splitting}

Write $F=F_c-F_e$ with
\begin{equation}
    F_c(u)=\theta u\log u,\qquad
    F_e(u)=\frac{\theta_0}{2}u^2,
\end{equation}
and $f_c=F_c'$, $f_e=F_e'$. For a time step $\tau>0$ and $t^n=n\tau$, the
first-order convex splitting scheme for \eqref{eq:abstract-evol} reads
\begin{equation}
\label{eq:discrete_scheme}
    (-\Delta)^{-1}\frac{u_m^{n+1}-u_m^n}{\tau}
    -\epsilon^2\Delta u_m^{n+1}
    + f_c(u_m^{n+1}) - f_e(u_m^n)
    - \lambda^{n+1}
    = 0,
    \quad m=1,\dots,M,
\end{equation}
subject to $\sum_{m=1}^M u_m^{n+1}=1$, where
\begin{equation}
\label{eq:multiplier}
    \lambda^{n+1}
    = \frac1M\sum_{s=1}^M\bigl(f_c(u_s^{n+1})-f_e(u_s^n)\bigr).
\end{equation}
Integrating \eqref{eq:discrete_scheme} against constants shows that each
component conserves its spatial mean, so the action of $(-\Delta)^{-1}$ on the
increments is well-defined. Equivalently,
\begin{equation}
\label{eq:discrete_scheme_flux}
    \frac{u_m^{n+1}-u_m^n}{\tau}
    = \Delta\Bigl(
    -\epsilon^2\Delta u_m^{n+1}
    + f_c(u_m^{n+1}) - f_e(u_m^n)
    - \lambda^{n+1}
    \Bigr).
\end{equation}

\begin{proposition}
\label{prop:energy_dissipation}
Assume periodic boundary conditions. Then any solution of the time-discrete
scheme \eqref{eq:discrete_scheme} (at the continuous-operator level) satisfies,
for every $\tau>0$,
\begin{equation}
    \mathcal{E}[u_1^{n+1},\dots,u_M^{n+1}]
    - \mathcal{E}[u_1^n,\dots,u_M^n]
    \le
    -\frac1\tau\sum_{m=1}^M
    \|u_m^{n+1}-u_m^n\|_{(-\Delta)^{-1}}^2,
\end{equation}
where $\|v\|_{(-\Delta)^{-1}}^2=\langle(-\Delta)^{-1}v,v\rangle$.
\end{proposition}

\begin{proof}
Write $\delta u_m=u_m^{n+1}-u_m^n$. The interfacial identity from integration
by parts, and the inequalities from convexity of $F_c$ and $F_e$, are the
standard convex-splitting argument
\cites{eyre1998unconditionally, chen2019positivity}. Summed over components,
they produce the increments of $\mathcal{E}$ and the dissipation terms
$\tau^{-1}\|\delta u_m\|_{(-\Delta)^{-1}}^2$. The scalar logarithmic case is
recorded in \cite{li2025overcoming}.

The term special to the simplex is the multiplier. Summing
\eqref{eq:discrete_scheme} over $m$ and using \eqref{eq:multiplier} together
with $\Delta 1=0$ yields $(-\Delta)^{-1}(e/\tau)-\epsilon^2\Delta e=0$ with
$e:=\sum_m u_m^{n+1}-1$. Mean conservation of each component together with
$\sum_m u_m^n=1$ forces $e$ to be mean-zero, so positive definiteness of
$(-\Delta)^{-1}$ on that subspace yields $e=0$. Hence $\sum_m\delta u_m=0$,
and the multiplier term drops out of the energy balance.
\end{proof}

\subsection{Spatial discretization and equivalent minimization}
\label{subsec:spatial}
\label{subsec:optimization}

All fully discrete statements below use a uniform Cartesian grid of mesh
size $h$ with $N$ degrees of freedom per component and periodic boundary
conditions. Let $\boldsymbol{\Delta}_h$ denote the standard second-order
centered Laplacian (five-point stencil in 2D, seven-point in 3D).
On the periodic torus its eigenvalues lie in $\bigl[-4d/h^2,0\bigr]$, so those
of $-\boldsymbol{\Delta}_h$ on the discrete mean-zero subspace lie in
$\bigl[\lambda_{\min}(-\boldsymbol{\Delta}_h),\,4d/h^2\bigr]$ with
$\lambda_{\min}(-\boldsymbol{\Delta}_h)\ge c_{\Omega}>0$. Write
$\mathbf{L}=-\epsilon^2\boldsymbol{\Delta}_h$ and
$\mathbf{A}=(-\boldsymbol{\Delta}_h)^{-1}$ on the discrete mean-zero subspace
(equivalently, on fluctuations about the conserved mean of each component).
Discrete inner products are the standard Euclidean products on grid vectors.

\begin{remark}
\label{rem:metric_spaces}
The matrix $\mathbf{A}=(-\boldsymbol{\Delta}_h)^{-1}$ is defined on the
mean-zero subspace $\mathbb{R}^N_0=\{\mathbf{q}:\mathbf{1}^\top\mathbf{q}=0\}$;
equivalently we use the Moore--Penrose inverse on $\mathbb{R}^N$ with
$\mathbf{A}\mathbf{1}=\mathbf{0}$. Every component is restricted to the affine
space $\{\mathbf{q}:\mathbf{1}^\top\mathbf{q}=\mathbf{1}^\top\mathbf{u}_m^n\}$,
so increments lie in $\mathbb{R}^N_0$ and $\|\cdot\|_{\mathbf{A}}$ is
well-defined.
\end{remark}

After spatial discretization, write
$\mathbf{u}=(\mathbf{u}_1,\dots,\mathbf{u}_M)$ for the fully discrete unknown,
with $\mathbf{u}_m\in\mathbb{R}^N$. For $\mathbf{q}\in\mathbb{R}^N$,
$\|\mathbf{q}\|_{\mathbf{L}}^2=\mathbf{q}^T\mathbf{L}\mathbf{q}$ and
$\|\mathbf{q}\|_{\mathbf{A}}^2=\mathbf{q}^T\mathbf{A}\mathbf{q}$.
The fully discrete convex-splitting scheme reads
\begin{equation}
\label{eq:fully_discrete_scheme}
    \frac1\tau\mathbf{A}(\mathbf{u}_m^{n+1}-\mathbf{u}_m^n)
    + \mathbf{L}\mathbf{u}_m^{n+1}
    + f_c(\mathbf{u}_m^{n+1})-f_e(\mathbf{u}_m^n)
    - \boldsymbol{\lambda}^{n+1}
    = \mathbf{0},
    \quad m=1,\dots,M,
\end{equation}
subject to $\sum_{m=1}^M\mathbf{u}_m^{n+1}=\mathbf{1}$, where
\begin{equation}
\label{eq:fully_discrete_multiplier}
    \boldsymbol{\lambda}^{n+1}
    = \frac1M\sum_{s=1}^M\bigl(f_c(\mathbf{u}_s^{n+1})-f_e(\mathbf{u}_s^n)\bigr).
\end{equation}
The associated discrete free energy is
\begin{equation}
\label{eq:discrete_energy}
    \mathcal{E}_h[\mathbf{u}_1,\dots,\mathbf{u}_M]
    = \sum_{m=1}^M\Biggl(
    \frac12\|\mathbf{u}_m\|_{\mathbf{L}}^2
    + \langle\mathbf{1},F(\mathbf{u}_m)\rangle
    \Biggr),
\end{equation}
The update is equivalently characterized by minimizing
\begin{equation}
\label{eq:functional_J}
    J(\mathbf{u})
    = \sum_{m=1}^M\Biggl(
    \frac1{2\tau}\|\mathbf{u}_m-\mathbf{u}_m^n\|_{\mathbf{A}}^2
    + \frac12\|\mathbf{u}_m\|_{\mathbf{L}}^2
    + \langle\mathbf{1},F_c(\mathbf{u}_m)\rangle
    - \langle\mathbf{u}_m,f_e(\mathbf{u}_m^n)\rangle
    \Biggr),
\end{equation}
Precisely,
\begin{equation}
\label{eq:minimization}
    \underset{\mathbf{u}\in\mathcal{U}^n}{\arg\min}
    \, J(\mathbf{u}),
\end{equation}
where the feasible set is
\begin{equation}
\label{eq:feasible_set}
    \mathcal{U}^n
    =
    \Bigl\{\mathbf{u}:
    \sum_{m=1}^M\mathbf{u}_m=\mathbf{1},\ 
    \mathbf{1}^\top\mathbf{u}_m=\mathbf{1}^\top\mathbf{u}_m^n\
    (m=1,\dots,M)\Bigr\}.
\end{equation}
Every feasible point of $\mathcal{U}^n$ conserves the componentwise means of
$\mathbf{u}^n$, so the increments lie in $\mathbb{R}^N_0$ and
$\|\cdot\|_{\mathbf{A}}$ is well-defined. If the initial data lie in
$\mathcal{S}$ with the prescribed means, the intersection of $\mathcal{U}^n$ with
$(0,1)^{M\times N}$ is nonempty.
The constraint set $\mathcal{U}^n$ is closed, and the minimum of $J$ is
attained in $\mathcal{U}^n\cap(0,1)^{M\times N}$.

\begin{proposition}
\label{prop:strict_convexity}
The functional $J$ in \eqref{eq:functional_J} is strictly convex on
$(0,1)^{M\times N}$, and \eqref{eq:minimization} admits a unique global
minimizer in $\mathcal{U}^n\cap(0,1)^{M\times N}$. Moreover, a point
$\mathbf{u}^{n+1}\in\mathcal{U}^n\cap(0,1)^{M\times N}$ solves the fully
discrete scheme
\eqref{eq:fully_discrete_scheme}--\eqref{eq:fully_discrete_multiplier}
if and only if it is the unique minimizer of \eqref{eq:minimization}.
\end{proposition}

\begin{proof}
The Hessian of $J$ with respect to $(\mathbf{u}_1,\dots,\mathbf{u}_M)$ is
block diagonal, with the $m$-th block equal to
\begin{equation}
    \frac1\tau\mathbf{A}+\mathbf{L}+\diag\biggl(\frac{\theta}{u_{m,1}},\dots,
    \frac{\theta}{u_{m,N}}\biggr).
\end{equation}
Here $\mathbf{A}$ and $\mathbf{L}$ are symmetric positive semi-definite on
$\mathbb{R}^N$ (and $\mathbf{A}$ is positive definite on the discrete mean-zero
space), while $\theta/u_{m,i}>0$ on $(0,1)$.
The diagonal entropic contribution makes each block positive definite, so $J$
is strictly convex on $(0,1)^{M\times N}$. The feasible set $\mathcal{U}^n$ in
\eqref{eq:feasible_set} is a nonempty closed convex affine set. Moreover
$f_c(u)=\theta(\log u+1)\to-\infty$ as $u\to0^+$, so a minimizer cannot lie on
the simplex boundary. Combined with strict convexity, a unique global
minimizer therefore exists in the relative interior of the constraint set.

Differentiating $J$ subject to $\sum_m\mathbf{u}_m=\mathbf{1}$ yields the
stationarity condition
\begin{equation}
    \frac1\tau\mathbf{A}(\mathbf{u}_m-\mathbf{u}_m^n)
    + \mathbf{L}\mathbf{u}_m
    + f_c(\mathbf{u}_m)-f_e(\mathbf{u}_m^n)
    - \boldsymbol{\lambda}
    = \mathbf{0},
    \quad m=1,\dots,M,
\end{equation}
with
$\boldsymbol{\lambda}
=\frac1M\sum_s\bigl(f_c(\mathbf{u}_s)-f_e(\mathbf{u}_s^n)\bigr)$.
Thus every minimizer of \eqref{eq:minimization} solves
\eqref{eq:fully_discrete_scheme}--\eqref{eq:fully_discrete_multiplier}.
Conversely, any solution of the scheme in $\mathcal{U}^n\cap(0,1)^{M\times N}$
satisfies the first-order optimality condition for the convex problem
\eqref{eq:minimization}, hence is its unique global minimizer.
\end{proof}

\begin{proposition}
\label{prop:discrete_energy_dissipation}
Let $(\mathbf{u}_1^{n+1},\dots,\mathbf{u}_M^{n+1})$ be the unique solution of
\eqref{eq:minimization} (equivalently, of
\eqref{eq:fully_discrete_scheme}--\eqref{eq:fully_discrete_multiplier}).
Then, for every $\tau>0$,
\begin{equation}
    \mathcal{E}_h[\mathbf{u}_1^{n+1},\dots,\mathbf{u}_M^{n+1}]
    - \mathcal{E}_h[\mathbf{u}_1^n,\dots,\mathbf{u}_M^n]
    \le
    -\frac1\tau\sum_{m=1}^M
    \|\mathbf{u}_m^{n+1}-\mathbf{u}_m^n\|_{\mathbf{A}}^2.
\end{equation}
\end{proposition}

\begin{proof}
The interfacial and bulk increments are the same convex-splitting estimates as
in Proposition~\ref{prop:energy_dissipation}, with $(-\Delta)^{-1}$ and
$-\epsilon^2\Delta$ replaced by $\mathbf{A}$ and $\mathbf{L}$. Feasibility
gives $\sum_m(\mathbf{u}_m^{n+1}-\mathbf{u}_m^n)=\mathbf{0}$, so the multiplier
term vanishes.
\end{proof}

The logarithmic singularity therefore appears as a barrier for a uniquely
solvable, strictly convex problem. An ADMM solver for \eqref{eq:minimization}
is developed in the next section.

\section{ADMM solver}
\label{sec:model}

This section constructs an ADMM solver for the discrete minimization
\eqref{eq:minimization}. Relative to the scalar ADMM framework of
\cite{li2025overcoming}, the new algorithmic ingredient is a pointwise
proximal that couples all $M$ components through the simplex constraint. We
split the objective into a quadratic linear part and a local
logarithmic part, solve the former by FFT and the latter by an
$\mathcal{O}(M)$ Lagrange--Newton method.

\subsection{ADMM formulation}
\label{subsec:admm_formulation}

By Proposition~\ref{prop:strict_convexity}, the update
\eqref{eq:fully_discrete_scheme}--\eqref{eq:fully_discrete_multiplier} is the
unique minimizer of \eqref{eq:minimization}. Introduce the stacked unknowns
\begin{equation}
    \mathbf{v}=(\mathbf{v}_1,\dots,\mathbf{v}_M),
    \qquad
    \mathbf{w}=(\mathbf{w}_1,\dots,\mathbf{w}_M),
\end{equation}
with $\mathbf{v}_m,\mathbf{w}_m\in\mathbb{R}^N$ for each $m$, and rewrite
\eqref{eq:minimization} as
\begin{equation}
\label{eq:admm_formulation}
    \begin{aligned}
    \min_{\mathbf{v},\mathbf{w}}\quad
    & J_1(\mathbf{v})+J_2(\mathbf{w}),\\
    \text{subject to}\quad
    & \mathbf{v}_m=\mathbf{w}_m,\qquad m=1,\dots,M,
    \end{aligned}
\end{equation}
where
\begin{equation}
\label{eq:J1}
    J_1(\mathbf{v})
    = \sum_{m=1}^M\Biggl(
    \frac1{2\tau}\|\mathbf{v}_m-\mathbf{u}_m^n\|_{\mathbf{A}}^2
    + \frac12\|\mathbf{v}_m\|_{\mathbf{L}}^2
    \Biggr)
\end{equation}
and
\begin{equation}
\label{eq:J2}
    J_2(\mathbf{w})
    =
    \begin{cases}
    \displaystyle
    \sum_{m=1}^M\Biggl(
    \langle\mathbf{1},F_c(\mathbf{w}_m)\rangle
    - \langle\mathbf{w}_m,f_e(\mathbf{u}_m^n)\rangle
    \Biggr),
    &
   w_{m,i}\ge 0\text{ for all }m,i,\text{ and } \sum_{m=1}^M\mathbf{w}_m=\mathbf{1},\\
    +\infty, & \text{otherwise.}
    \end{cases}
\end{equation}
Here $F_c(0)=0$. Thus $J_2:\mathbb{R}^{MN}\to(-\infty,+\infty]$ is
closed, proper, and convex, and its minimization over $\mathbb{R}^{MN}$ is
unconstrained.
On the constraint set of \eqref{eq:minimization} one has $J=J_1+J_2$.

Let $\rho>0$, $\omega\in\bigl(0,(\sqrt5+1)/2\bigr)$, and let $\mathbf{z}_m$ be
scaled dual variables for $\mathbf{v}_m=\mathbf{w}_m$. Identifying $J_2$ with
the first block $g$ and $J_1$ with the second block $f$ in the classical ADMM of
\cite{deng2016global}, the ADMM iteration is
\begin{subequations}
\label{eq:admm_iterations}
\begin{align}
\label{eq:w_update}
    \mathbf{w}^{(k+1)}
    &= \argmin_{\mathbf{w}}
    \Biggl\{
    J_2(\mathbf{w})
    + \sum_{m=1}^M\frac{\rho}{2}
    \|\mathbf{v}_m^{(k)}-\mathbf{w}_m+\mathbf{z}_m^{(k)}\|_2^2
    \Biggr\},
    \\
\label{eq:v_update}
    \mathbf{v}^{(k+1)}
    &= \argmin_{\mathbf{v}}
    \Biggl\{
    J_1(\mathbf{v})
    + \sum_{m=1}^M\frac{\rho}{2}
    \|\mathbf{v}_m-\mathbf{w}_m^{(k+1)}+\mathbf{z}_m^{(k)}\|_2^2
    \Biggr\},
    \\
\label{eq:z_update}
    \mathbf{z}_m^{(k+1)}
    &= \mathbf{z}_m^{(k)}
    + \omega\bigl(\mathbf{v}_m^{(k+1)}-\mathbf{w}_m^{(k+1)}\bigr),
    \quad m=1,\dots,M.
\end{align}
\end{subequations}
The admissible range for $\omega$ is that required by the two-block ADMM
theory of \cite{deng2016global}, used in Section~\ref{sec:convergence}.

The $\mathbf{v}$-step decouples in $m$. Its optimality condition is the linear
system
\begin{equation}
\label{eq:v_linear}
    \Biggl(\frac1\tau\mathbf{A}+\mathbf{L}+\rho\mathbf{I}\Biggr)
    \mathbf{v}_m^{(k+1)}
    =
    \frac1\tau\mathbf{A}\mathbf{u}_m^n
    + \rho\bigl(\mathbf{w}_m^{(k+1)}-\mathbf{z}_m^{(k)}\bigr),
    \quad m=1,\dots,M.
\end{equation}
Under periodic boundary conditions, the left-hand side is diagonal in Fourier
space and may be inverted by FFT. The constant Fourier mode of
$\frac1\tau\mathbf{A}+\mathbf{L}+\rho\mathbf{I}$ reduces to $\rho$, so the
zero wave number is controlled by the penalty
(Remark~\ref{rem:metric_spaces}).

\begin{lemma}
\label{lem:simplex_invariance}
Assume $\sum_{m=1}^M\mathbf{u}_m^n=\mathbf{1}$,
$\mathbf{v}_m^{(0)}=\mathbf{w}_m^{(0)}=\mathbf{u}_m^n$, and
$\mathbf{z}_m^{(0)}=\mathbf{0}$.
Then for every $k\ge0$,
\begin{equation}
    \sum_{m=1}^M\mathbf{w}_m^{(k)}=\mathbf{1},
    \qquad
    \sum_{m=1}^M\mathbf{z}_m^{(k)}=\mathbf{0},
    \qquad
    \sum_{m=1}^M\mathbf{v}_m^{(k)}=\mathbf{1}.
\end{equation}
\end{lemma}

\begin{proof}
We proceed by induction on $k$. The $\mathbf{w}$-update \eqref{eq:w_update}
enforces $\sum_m\mathbf{w}_m^{(k+1)}=\mathbf{1}$ by construction of $J_2$.
Summing \eqref{eq:v_linear} over $m$ and using
$\mathbf{L}\mathbf{1}=\mathbf{0}$ together with $\mathbf{A}\mathbf{1}=\mathbf{0}$
shows that $\sum_m\mathbf{z}_m^{(k)}=\mathbf{0}$ implies
$\sum_m\mathbf{v}_m^{(k+1)}=\mathbf{1}$. The dual update \eqref{eq:z_update}
then preserves $\sum_m\mathbf{z}_m^{(k+1)}=\mathbf{0}$.
\end{proof}

\subsection{Pointwise proximal and $\mathcal{O}(M)$ Newton step}
\label{subsec:w_proximal}

The $\mathbf{w}$-step is local. At each grid index $i=1,\dots,N$ one solves
\begin{equation}
\label{eq:nonlinear_subproblem}
    \begin{aligned}
    \min_{w_{1,i},\dots,w_{M,i}}\quad
    &\sum_{m=1}^M\Biggl(
    F_c(w_{m,i})-f_e(u_{m,i}^n)\,w_{m,i}
    + \frac{\rho}{2}(v_{m,i}^{(k)}-w_{m,i}+z_{m,i}^{(k)})^2
    \Biggr),\\
    \text{subject to}\quad
    &\sum_{m=1}^M w_{m,i}=1.
    \end{aligned}
\end{equation}
With a Lagrange multiplier $\lambda_i$ for the equality, the critical-point
equations are
\begin{equation}
\label{eq:w_kkt}
    \theta\log w_{m,i}+\theta-f_e(u_{m,i}^n)
    - \rho\bigl(v_{m,i}^{(k)}-w_{m,i}+z_{m,i}^{(k)}\bigr)
    + \lambda_i
    = 0,
    \quad
    \sum_{m=1}^M w_{m,i}=1.
\end{equation}

\begin{proposition}
\label{prop:w_subproblem}
For each grid index $i$, problem \eqref{eq:nonlinear_subproblem} is a
minimization over the closed set $\sum_{m=1}^M w_{m,i}=1$. It admits a unique
minimizer, and that minimizer satisfies $w_{m,i}>0$. The minimizer is
characterized by the KKT system \eqref{eq:w_kkt}.
\end{proposition}

\begin{proof}
On $\{w_{m,i}>0:\sum_m w_{m,i}=1\}$ the objective is smooth and strictly
convex, since the Hessian diagonal entries $\theta/w_{m,i}+\rho$ are positive.
As any coordinate approaches $0$, $f_c(w)=\theta(\log w+1)\to-\infty$, so no
minimizer lies on the boundary. The minimizer is therefore unique, satisfies
$w_{m,i}>0$, and coincides with the unique critical point of
\eqref{eq:w_kkt}.
\end{proof}

The Hessian in $(w_{1,i},\dots,w_{M,i},\lambda_i)$ is an arrowhead matrix in the following form
\begin{equation}
\label{eq:arrowhead}
    H_i
    =
    \begin{pmatrix}
    D_i & \mathbf{1}\\
    \mathbf{1}^\top & 0
    \end{pmatrix},
    \qquad
    D_i=\diag\biggl(\frac{\theta}{w_{1,i}}+\rho,\dots,\frac{\theta}{w_{M,i}}+\rho\biggr).
\end{equation}
Its inverse is
\begin{equation}
\label{eq:sherman}
    H_i^{-1}
    =
    \begin{pmatrix}
    D_i^{-1}
    - \dfrac{D_i^{-1}\mathbf{1}\mathbf{1}^\top D_i^{-1}}{\mathbf{1}^\top D_i^{-1}\mathbf{1}}
    &
    \dfrac{D_i^{-1}\mathbf{1}}{\mathbf{1}^\top D_i^{-1}\mathbf{1}}\\[2.5ex]
    \dfrac{\mathbf{1}^\top D_i^{-1}}{\mathbf{1}^\top D_i^{-1}\mathbf{1}}
    &
    -\dfrac{1}{\mathbf{1}^\top D_i^{-1}\mathbf{1}}
    \end{pmatrix},
\end{equation}
so each Newton step costs $\mathcal{O}(M)$ operations; the total local cost
scales with the number of Newton iterations.

\begin{remark}
\label{rem:nonsymmetric_local}
The same ADMM splitting and local Newton solver apply when the components are
not structurally symmetric, so that the bulk potentials or the interaction
matrix need not be identical. The only change is that $H_i$ need not be
arrowhead, and the explicit inverse \eqref{eq:sherman} is replaced by a dense
KKT solve of cost $\mathcal{O}(M^3)$. For a small number of components this
extra cost is negligible.
\end{remark}

We initialize Newton from the
previous time step (or the previous outer ADMM iterate), which is
strictly positive at each grid point, and solve \eqref{eq:w_kkt} to a prescribed inner tolerance by
Lagrange--Newton with Armijo line search. Bound preservation of accepted
Newton iterates is analyzed in Lemma~\ref{lem:bound_preservation}.

\subsection{Stopping criterion and algorithm}
\label{subsec:algorithm}

Algorithm~\ref{alg:admm} summarizes one time step. We stop when the residual
\begin{equation}
\label{eq:admm_residual}
    r_k
    :=
    \sum_{m=1}^M\|\mathbf{v}_m^{(k)}-\mathbf{w}_m^{(k)}\|_2
\end{equation}
satisfies $r_k\le\gamma$. The residual is absolute and mesh-dependent; the
choice of $\gamma$ across examples is recorded in Section~\ref{sec:num}.
Energy dissipation in Proposition~\ref{prop:discrete_energy_dissipation}
refers to the exact minimizer of \eqref{eq:minimization}; with a finite
tolerance $\gamma$ the accepted update approximates that minimizer to accuracy
controlled by $r_k$. Finite outer stopping and finite Newton residuals place
Algorithm~\ref{alg:admm} slightly outside the exact two-block setting of
Section~\ref{sec:convergence}; in the numerical examples the local Newton
residual is driven well below $\gamma$, so that the outer residual dominates
the reported iteration counts.

We set $\mathbf{u}_m^{n+1}=\mathbf{w}_m^{(k+1)}$ rather than
$\mathbf{v}_m^{(k+1)}$. The $\mathbf{w}$-block enforces the simplex constraint
and inherits positivity from Proposition~\ref{prop:w_subproblem}. At
termination, $\|\mathbf{v}^{(k+1)}-\mathbf{w}^{(k+1)}\|_2\le\gamma$.

\begin{algorithm}[!t]
\caption{ADMM for one convex-splitting time step}
\label{alg:admm}
\raggedright
1.\ Set $\mathbf{v}_m^{(0)}=\mathbf{w}_m^{(0)}=\mathbf{u}_m^n$,
$\mathbf{z}_m^{(0)}=\mathbf{0}$ ($m=1,\dots,M$), and choose $\rho>0$,
$\omega\in\bigl(0,(\sqrt5+1)/2\bigr)$.\\
2.\ For $k=0,1,2,\dots$, until $r_k\le\gamma$:\\
\quad(a)\ solve \eqref{eq:nonlinear_subproblem} at every grid point by
Lagrange--Newton with Armijo line search and the update \eqref{eq:sherman};\\
\quad(b)\ compute $\mathbf{v}_m^{(k+1)}$ from \eqref{eq:v_linear};\\
\quad(c)\ update $\mathbf{z}_m^{(k+1)}$ by \eqref{eq:z_update}.\\
3.\ Set $\mathbf{u}_m^{n+1}=\mathbf{w}_m^{(k+1)}$.
\end{algorithm}

\section{Convergence analysis}
\label{sec:convergence}

This section establishes bound preservation of the local proximal, global
convergence of the ADMM iteration, and a linear rate on a fixed spatial mesh.
After discretization, the metric matrix $\mathbf{A}$ is strongly positive
definite on a finite-dimensional space, so the quadratic $\mathbf{v}$-block is
strongly convex and gradient-Lipschitz for every $\tau>0$, without a Lipschitz
assumption on the singular map $f_c$. This discrete strong convexity is the
source of the linear rate below. Throughout, the theorems refer to the
exact two-block ADMM iteration \eqref{eq:admm_iterations} with exact block
solves; finite outer tolerance and finite Newton residuals in
Algorithm~\ref{alg:admm} are not analyzed.

\subsection{Setting and assumptions}
\label{subsec:conve_setting}

Throughout, $\mathbf{A}$ and $\mathbf{L}$ are the matrices from
Section~\ref{sec:review}, and the ADMM iteration is \eqref{eq:admm_iterations}.
A unique minimizer of \eqref{eq:minimization} exists by
Proposition~\ref{prop:strict_convexity}. All convergence statements assume
that both blocks are solved exactly. In particular, the theorems do not cover
finite outer tolerance or finite Newton residuals in
Algorithm~\ref{alg:admm}.

By \eqref{eq:J2}, $J_2$ equals the logarithmic expression when every
component is nonnegative and the components sum to one, with $F_c(0)=0$, and
equals $+\infty$ otherwise. Thus $J_2$ is closed, proper, and convex on
$\mathbb{R}^{MN}$.

\subsection{Discrete spaces and positive definiteness}
\label{subsec:discrete_pd}

\begin{definition}
\label{def:discrete_space}
Let $h>0$ be the mesh size and $N$ the number of degrees of freedom per
component. Write $\mathbb{R}^N_0=\{\mathbf{q}\in\mathbb{R}^N:\mathbf{1}^\top\mathbf{q}=0\}$
for the discrete mean-zero subspace, and set $\mathcal{X}_h=\mathbb{R}^N_0$.
The matrix $\mathbf{A}=(-\boldsymbol{\Delta}_h)^{-1}$ acts on this space.
\end{definition}

\begin{definition}
\label{def:strong_pd}
A symmetric matrix $\mathbf{B}$ is strongly positive definite on a subspace
$\mathcal{X}\subset\mathbb{R}^N$ with modulus $\mu>0$ if
\begin{equation}
    \mathbf{q}^\top\mathbf{B}\mathbf{q}
    \ge
    \mu\|\mathbf{q}\|_2^2
    \qquad\text{for all }\mathbf{q}\in\mathcal{X}.
\end{equation}
\end{definition}

\begin{remark}
\label{rem:cont_vs_disc}
On the continuous mean-zero space, $(-\Delta)^{-1}$ is positive
definite but not strongly so: the eigenvalues $1/\lambda_k$ accumulate at $0$.
On a finite grid, the spectrum is finite and $\mu_{\mathbf{A}}(h)>0$.
\end{remark}

\begin{proposition}
\label{prop:A_strong_pd}
On $\mathcal{X}_h$ the matrix $\mathbf{A}=(-\boldsymbol{\Delta}_h)^{-1}$ is
strongly positive definite: there exist
$0<\mu_{\mathbf{A}}\le L_{\mathbf{A}}<\infty$, depending on $h$, such that
every eigenvalue of $\mathbf{A}$ on $\mathcal{X}_h$ lies in
$[\mu_{\mathbf{A}},L_{\mathbf{A}}]$. In particular
\begin{equation}
\label{eq:A_spectrum}
    \mu_{\mathbf{A}}\ge\frac{h^2}{4d},
    \qquad
    L_{\mathbf{A}}\le C_{\Omega},
\end{equation}
where $C_{\Omega}$ depends only on the diameter of $\Omega$.
\end{proposition}

\begin{proof}
The eigenvalues of $-\boldsymbol{\Delta}_h$ on $\mathbb{R}^N_0$ lie in
$\bigl[\lambda_{\min}(-\boldsymbol{\Delta}_h),\,4d/h^2\bigr]$ with
$\lambda_{\min}(-\boldsymbol{\Delta}_h)\ge c_{\Omega}>0$, as recorded in
Section~\ref{subsec:spatial}. Hence those of $(-\boldsymbol{\Delta}_h)^{-1}$
lie in
$\bigl[h^2/(4d),\,1/\lambda_{\min}(-\boldsymbol{\Delta}_h)\bigr]$.
\end{proof}

Define
\begin{equation}
\label{eq:f_vblock}
    f(\mathbf{v})
    =
    \sum_{m=1}^M\Biggl(
    \frac1{2\tau}\|\mathbf{v}_m-\mathbf{u}_m^n\|_{\mathbf{A}}^2
    + \frac12\|\mathbf{v}_m\|_{\mathbf{L}}^2
    \Biggr),
\end{equation}
with Hessian $\mathbf{H}_f=\frac1\tau\mathbf{A}+\mathbf{L}$ (block-diagonal in
$m$).

\begin{proposition}
\label{prop:f_strong_convex}
Along the admissible affine space of Definition~\ref{def:discrete_space},
the functional $f$ is strongly convex in directions from $\mathcal{X}_h^M$ with
modulus $\mu_f$ and has an $L_f$-Lipschitz gradient on those directions, where
\begin{equation}
\label{eq:mu_L_f}
    \mu_f
    =
    \lambda_{\min}\Bigl(\frac1\tau\mathbf{A}+\mathbf{L}\Bigr)
    \ge
    \frac{\mu_{\mathbf{A}}}{\tau},
    \qquad
    L_f
    =
    \lambda_{\max}\Bigl(\frac1\tau\mathbf{A}+\mathbf{L}\Bigr)
    \le
    \frac{L_{\mathbf{A}}}{\tau}+\lambda_{\max}(\mathbf{L}).
\end{equation}
In particular $\mu_f>0$ for every $\tau>0$ and every $h>0$. Set
$\kappa_f=L_f/\mu_f$.
\end{proposition}

\begin{proof}
The bounds follow from Proposition~\ref{prop:A_strong_pd} and positive
semi-definiteness of $\mathbf{L}$. Strong convexity and Lipschitz continuity of
$\nabla f$ are equivalent to these spectral bounds on the Hessian.
\end{proof}

\begin{remark}
\label{rem:no_Lipschitz_fc}
The Hessian of $f$ does not involve the logarithm. In the ADMM splitting, $F_c$
appears only in the $\mathbf{w}$-block, which is required only to be convex.
Thus a linear rate for \eqref{eq:admm_iterations} does not need a Lipschitz
bound on $f_c(u)=\theta\log u+\theta$ near $u=0$, nor a strict-separation
hypothesis that would restore such a bound.
\end{remark}

\subsection{Bound preservation}
\label{subsec:bound_preservation}

\begin{lemma}
\label{lem:bound_preservation}
Every accepted iterate of the Lagrange--Newton solver for
\eqref{eq:nonlinear_subproblem}, with an Armijo line search, satisfies
$w_{m,i}\in(0,1)$. Moreover, on the open simplex, $H_i$ in
\eqref{eq:arrowhead} is nonsingular.
\end{lemma}

\begin{proof}
Under the setting of Proposition~\ref{prop:w_subproblem}, the objective is
smooth and strictly convex on the open simplex, so $D_i$ in
\eqref{eq:arrowhead} is positive definite and $H_i$ is nonsingular. An Armijo
search from an interior point rejects any trial step that leaves $(0,1)^M$,
and all accepted Newton iterates remain in $(0,1)$. Global convergence of
Newton with Armijo line search for this equality-constrained problem follows
from standard arguments \cite{forsgren1993newton}.
\end{proof}

\subsection{Global convergence}
\label{subsec:global_convergence}

\begin{theorem}
\label{thm:global_convergence}
Assume that both blocks in \eqref{eq:admm_iterations} are solved exactly.
Then, for any $\rho>0$, any $\tau>0$, and any
$\omega\in\bigl(0,(\sqrt5+1)/2\bigr)$, the sequence
$\{(\mathbf{v}^{(k)},\mathbf{w}^{(k)},\mathbf{z}^{(k)})\}$ converges to a
saddle point of \eqref{eq:admm_formulation}. In particular,
$\mathbf{v}^{(k)}$ and $\mathbf{w}^{(k)}$ converge to the unique minimizer of
\eqref{eq:minimization}.
\end{theorem}

\begin{proof}
We verify the hypotheses of the two-block ADMM theory in
\cite{deng2016global}. The functional $J_1$ in \eqref{eq:J1} is convex on the
admissible space of Definition~\ref{def:discrete_space}, and $J_2$ in
\eqref{eq:J2} is closed, proper, and convex on $\mathbb{R}^{MN}$. The coupling
constraints $\mathbf{v}_m=\mathbf{w}_m$ are linear with full-rank identity
operators. Both blocks are solved exactly by assumption: the $\mathbf{v}$-update
is a linear solve, and the $\mathbf{w}$-update is the unique proximal
minimizer. The relaxation parameter lies in the admissible range
$\omega\in\bigl(0,(\sqrt5+1)/2\bigr)$.

Under these hypotheses, \cite{deng2016global} yields that the augmented
Lagrangian decreases along the iteration and that the primal residual
$\mathbf{v}^{(k)}-\mathbf{w}^{(k)}$ and the dual increments tend to zero.
Boundedness of the iterates follows from coercivity of $J_1+J_2$ on the open
simplex: $J_2=+\infty$ outside the nonnegative vectors of unit sum in
\eqref{eq:J2}, while the quadratic $\mathbf{v}$-block is coercive on the
finite-dimensional space $\mathcal{X}_h$, so every limit point is a saddle
point of \eqref{eq:admm_formulation}. Uniqueness of the primal limit is
Proposition~\ref{prop:strict_convexity}.
\end{proof}

\subsection{Linear rate}
\label{subsec:linear_rate}

Let $(\mathbf{v}^\ast,\mathbf{w}^\ast,\mathbf{z}^\ast)$ be a saddle point of
\eqref{eq:admm_formulation}, with $\mathbf{v}^\ast=\mathbf{w}^\ast$ equal to the
minimizer of \eqref{eq:minimization}.

\begin{definition}
\label{def:error_Ek}
Set
\begin{equation}
\label{eq:error_Ek}
    E^{(k)}
    :=
    \sum_{m=1}^M\Bigl(
    \|\mathbf{v}_m^{(k)}-\mathbf{v}_m^\ast\|_2^2
    + \|\mathbf{w}_m^{(k)}-\mathbf{w}_m^\ast\|_2^2
    + \|\mathbf{z}_m^{(k)}-\mathbf{z}_m^\ast\|_2^2
    \Bigr).
\end{equation}
The symbol $E^{(k)}$ is the squared error of the ADMM iteration. It is distinct
from the free energies $\mathcal{E}$ and $\mathcal{E}_h$.
\end{definition}

\begin{lemma}
\label{lem:residual_vs_E}
The residual \eqref{eq:admm_residual} satisfies
\begin{equation}
\label{eq:residual_vs_E}
\begin{aligned}
    r_k
    &=
    \sum_{m=1}^M\|\mathbf{v}_m^{(k)}-\mathbf{w}_m^{(k)}\|_2
    \\
    &\le
    \sum_{m=1}^M\Bigl(
    \|\mathbf{v}_m^{(k)}-\mathbf{v}_m^\ast\|_2
    + \|\mathbf{w}_m^{(k)}-\mathbf{w}_m^\ast\|_2
    \Bigr)
    \le
    \sqrt{2M}\,\bigl(E^{(k)}\bigr)^{1/2}.
\end{aligned}
\end{equation}
Consequently, linear decay of $E^{(k)}$ implies linear decay of $r_k$, but
empirical fits based on $r_k$ need not reproduce the Lyapunov factor for
$E^{(k)}$ exactly.
\end{lemma}

\begin{proof}
The first inequality uses $\mathbf{v}^\ast=\mathbf{w}^\ast$ and the triangle
inequality; the second is Cauchy--Schwarz.
\end{proof}

\begin{proposition}
\label{prop:admm_linear_hypotheses}
Assume Proposition~\ref{prop:f_strong_convex} and exact block minimization as
in Theorem~\ref{thm:global_convergence}. Then the two-block iteration satisfies
the hypotheses of \cite{deng2016global} for global linear convergence: $J_1$ is
strongly convex with modulus $\mu_f$ and has an $L_f$-Lipschitz gradient;
$J_2$ is closed, proper, and convex; and the constraint operators are
identities. In particular, $E^{(k)}$ is equivalent to the Lyapunov sequence of
that reference up to constants depending only on $\rho$, and the
optimal-penalty case is recorded in Lemma~\ref{lem:deng_cor31}.
\end{proposition}

\begin{proof}
Strong convexity and gradient Lipschitz continuity of $J_1$ are
Proposition~\ref{prop:f_strong_convex}. Convexity of $J_2$ and the identity
constraint are as in the proof of Theorem~\ref{thm:global_convergence}. The
same spectral bounds hold on fluctuations in $\mathcal{X}_h$. The
$\rho$-dependent equivalence of $E^{(k)}$ to the Lyapunov functional is that
of \cite{deng2016global}.
\end{proof}

\begin{theorem}
\label{thm:linear_convergence}
Fix $h>0$. Under the hypotheses of
Proposition~\ref{prop:admm_linear_hypotheses}, for any
$\tau>0$, any $\rho>0$, and any
$\omega\in\bigl(0,(\sqrt5+1)/2\bigr)$, there exists
$C(h,\tau,\rho,\omega)\in(0,1)$ such that
\begin{equation}
\label{eq:linear_rate}
    E^{(k)}
    \le
    \bigl[C(h,\tau,\rho,\omega)\bigr]^k E^{(0)},
    \qquad k\ge0.
\end{equation}
The factor $C$ depends on $h$ and $\tau$ only through $\mu_f$ and $L_f$ in
Proposition~\ref{prop:f_strong_convex}.
\end{theorem}

\begin{proof}
By Proposition~\ref{prop:admm_linear_hypotheses}, the present two-block
iteration meets the standing assumptions of the linear-rate theory in
\cite{deng2016global}: strong convexity and gradient Lipschitz continuity of
the $\mathbf{v}$-block ($J_1$, updated second, playing the role of $f$) with
moduli $(\mu_f,L_f)$, convexity of the $\mathbf{w}$-block ($J_2$, updated
first, playing the role of $g$), identity constraints, exact block
minimization, and relaxation parameter
$\omega\in\bigl(0,(\sqrt5+1)/2\bigr)$. Consequently
\cite{deng2016global}*{Theorem~3.1} yields a Lyapunov functional
$\mathcal{L}^{(k)}$, equivalent to $E^{(k)}$ up to $\rho$-dependent
constants, that contracts:
\begin{equation}
    \mathcal{L}^{(k+1)}
    \le
    C(\mu_f,L_f,\rho,\omega)\,
    \mathcal{L}^{(k)},
\end{equation}
with $C(\mu_f,L_f,\rho,\omega)\in(0,1)$. Transferring the contraction to
$E^{(k)}$ yields \eqref{eq:linear_rate}. Strong convexity
$\mu_f\ge\mu_{\mathbf{A}}/\tau>0$ holds for every $\tau>0$ on the fixed mesh,
so no step-size restriction enters the existence of $C$. The optimal-penalty
factor below is the specialization of
Lemma~\ref{lem:deng_cor31} to identity constraints.
\end{proof}

For self-containedness we record the explicit optimal-penalty rate of
\cite{deng2016global}. In that reference the two-block problem is written
$\min f(x)+g(y)$ subject to $Ax+By=b$, the classical ADMM uses penalty
$\beta>0$ and relaxation $\gamma=1$, and scenario~1 assumes that $f$ is strongly
convex with modulus $\nu_f>0$ and has an $L_f$-Lipschitz gradient, while $A$
has full row rank (and $g$ is merely convex). The squared Lyapunov quantity
$\|u^k-u^\ast\|_G^2$ then contracts by the factor $(1+\delta)^{-1}$ whenever
\begin{equation}
\label{eq:deng_Qlinear}
    \|u^k-u^\ast\|_G^2
    \ge
    (1+\delta)\,\|u^{k+1}-u^\ast\|_G^2.
\end{equation}

\begin{lemma}[\cite{deng2016global}*{Corollary~3.1}]
\label{lem:deng_cor31}
Under Assumptions~1--2 of \cite{deng2016global} and scenario~1 therein, the
classical ADMM sequence $\{u^k\}$ satisfies \eqref{eq:deng_Qlinear} with
\begin{equation}
\label{eq:deng_delta}
    \delta
    =
    2\Biggl(
    \frac{\beta\|A\|^2}{\nu_f}
    +
    \frac{L_f}{\beta\,\lambda_{\min}(AA^\top)}
    \Biggr)^{-1}.
\end{equation}
In particular, the choice
\begin{equation}
    \beta
    =
    \frac{\sqrt{L_f\nu_f}}{\|A\|\,\sqrt{\lambda_{\min}(AA^\top)}}
\end{equation}
yields the largest such $\delta$,
\begin{equation}
\label{eq:deng_delta_max}
    \delta_{\max}
    =
    \frac1{\sqrt{\kappa_A\kappa_f}},
\end{equation}
where $\kappa_A:=\lambda_{\max}(AA^\top)/\lambda_{\min}(AA^\top)$ is the condition
number of $AA^\top$ and $\kappa_f:=L_f/\nu_f$ is the condition number of $f$.
\end{lemma}

\begin{corollary}
\label{cor:C_opt}
In the present ADMM the splitting constraint is
$\mathbf{v}_m-\mathbf{w}_m=\mathbf{0}$, so the matrices of
Lemma~\ref{lem:deng_cor31} may be taken as identities
($\kappa_A=1$, $\|A\|=1$, $\lambda_{\min}(AA^\top)=1$). Identifying
$\nu_f=\mu_f$, $\beta=\rho$, and $\gamma=\omega=1$, one obtains
$\rho_{\mathrm{opt}}:=\sqrt{L_f\mu_f}$ and
\begin{equation}
\label{eq:C_opt}
    \delta_{\max}
    =
    \sqrt{\frac{\mu_f}{L_f}}
    =
    \frac1{\sqrt{\kappa_f}},
    \qquad
    C_{\mathrm{opt}}
    =
    \bigl(1+\delta_{\max}\bigr)^{-1}.
\end{equation}
The factor $\bigl(1+\delta_{\max}\bigr)^{-1}$ is for the squared Lyapunov used in
Definition~\ref{def:error_Ek} and in \eqref{eq:deng_Qlinear}; the same
reference yields $\bigl(1+\delta_{\max}\bigr)^{-1/2}$ for a norm-type measure.
\end{corollary}

\subsection{Mesh dependence of the rate}
\label{subsec:mesh_rate}

Assume $\mathbf{L}=-\epsilon^2\boldsymbol{\Delta}_h$ on a uniform mesh in
dimension $d$. The bounds below follow from
Propositions~\ref{prop:A_strong_pd} and~\ref{prop:f_strong_convex} together with
\eqref{eq:C_opt}.

\begin{proposition}
\label{prop:rate_CH}
For $\mathbf{A}=(-\boldsymbol{\Delta}_h)^{-1}$,
\begin{equation}
    \mu_f
    \ge
    \frac{h^2}{4d\tau},
    \qquad
    L_f
    \le
    \frac{C_{\Omega}}{\tau}+\frac{4d\epsilon^2}{h^2},
\end{equation}
and
\begin{equation}
    \delta_{\max}
    \ge
    \Biggl(
    \frac{4d C_{\Omega}}{h^2}
    + \frac{16d^2\epsilon^2\tau}{h^4}
    \Biggr)^{-1/2}.
\end{equation}
If $h\sim\epsilon$ and the second summand dominates, then
$\delta_{\max}=\mathcal{O}(\epsilon/\sqrt{\tau})$. The choice $\tau\sim h^2$
prevents $C_{\mathrm{opt}}\to1$ as $h\to0$.
\end{proposition}

\begin{remark}
\label{rem:rate_summary}
The mesh enters $C_{\mathrm{opt}}$ only through $\mu_{\mathbf{A}}$ and the
spectrum of $\mathbf{L}$. The continuous operator $(-\Delta)^{-1}$ alone
would give $\mu_{\mathbf{A}}=0$; the discrete lower bound
$\mu_{\mathbf{A}}(h)$ in Proposition~\ref{prop:A_strong_pd} is what yields
$\mu_f>0$ in Theorem~\ref{thm:linear_convergence}. Energy stability of the
convex-splitting scheme holds for every $\tau>0$. The ADMM contraction holds
for every $\tau>0$ on a fixed mesh, but it is not mesh-uniform: as $h\to0$
one needs $\tau\sim h^2$ to keep $C_{\mathrm{opt}}$ bounded away from~$1$.
\end{remark}

\section{Numerical experiments}
\label{sec:num}

This section reports numerical experiments for the first-order convex-splitting
scheme with the ADMM solver of Algorithm~\ref{alg:admm}. The predicted linear
rates and first-order temporal accuracy are verified first, followed by
representative two- and three-dimensional simulations, a near-singular stress
test, and an $M$-scalability study. The tests check empirical rates against
$C_{\mathrm{opt}}$, discrete energy decay, and open-simplex iterates.
Unless stated otherwise, $\omega=1$ and each time step stops when
$r_k\le\gamma$, with $r_k$ the residual \eqref{eq:admm_residual}. The values of
$\gamma$ and $\rho$ are recorded in each subsection. Throughout,
$\mathbf{A}=(-\boldsymbol{\Delta}_h)^{-1}$. In every reported
run the discrete energy decreases monotonically, consistent with
Proposition~\ref{prop:discrete_energy_dissipation} for the exact minimizer.

All computations were performed on a laptop with an Intel Core i9-13900HX
and 64~GB of RAM, running Ubuntu 22.04.5 LTS under WSL2 and using at most
8 threads. The solvers were compiled with g++~11.4.0
(\texttt{-std=c++17 -O3}) and linked to Eigen~3.4.0, with FFTW~3.3.8 for
the Fourier linear solves.

\subsection{Linear convergence rate test}
\label{subsec:admm_linear}

The linear-rate prediction of Theorem~\ref{thm:linear_convergence} is tested
by monitoring $r_k$. By
Lemma~\ref{lem:residual_vs_E}, linear decay of $E^{(k)}$ implies linear decay
of $r_k$. The setting is one-dimensional and ternary on
$\Omega=(0,L)$ with $L=2\pi$ and periodic boundary conditions,
\begin{equation}
    \epsilon=0.25,\qquad \theta=0.3,\qquad \theta_0=1,
\end{equation}
and initial data
\begin{equation}
\label{eq:admm_linear_init}
\begin{aligned}
    u_1^0&=\tfrac13+0.01\cos(1.5x),\\
    u_2^0&=\tfrac13+0.02\cos(x),\\
    u_3^0&=1-u_1^0-u_2^0.
\end{aligned}
\end{equation}
From \eqref{eq:admm_linear_init} one convex-splitting
step of size~$\tau$ is advanced to a frozen state $\mathbf{u}^n$, then
$K=200$ ADMM iterations are run with no early stopping. An empirical factor
$C_{\mathrm{num}}$ is obtained by least-squares fitting of
$\log r_k\approx a+k\log C_{\mathrm{num}}$ on a window of the semi-log residual
curve with high coefficient of determination $R^2$ (closeness of the fit to
perfect linearity; $R^2=1$ is exact).

\begin{figure}[!t]
\centering
\includegraphics[width=0.72\linewidth]{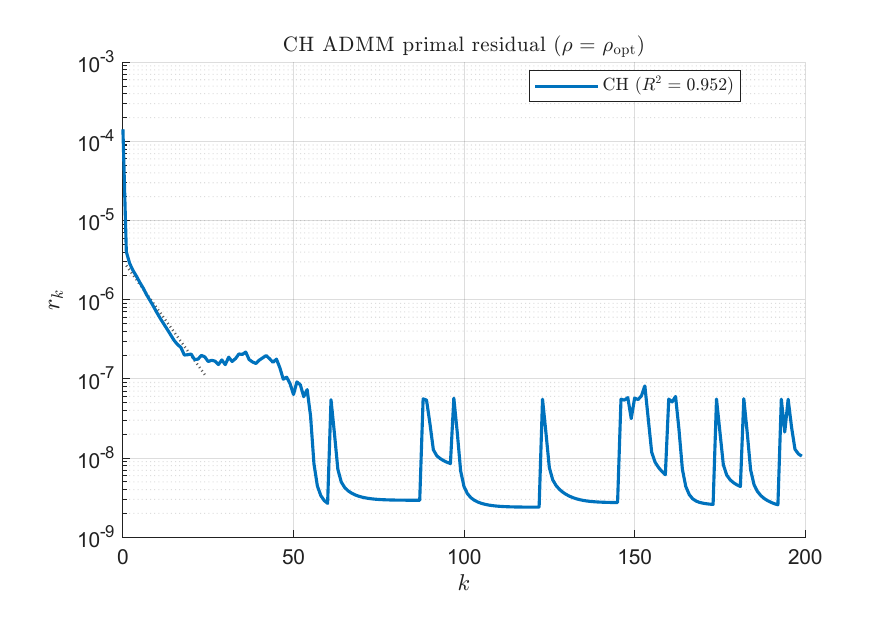}
\caption{Linear convergence rate test. Semi-log plot of $r_k$ versus~$k$ at
$\rho=\rho_{\mathrm{opt}}$ ($N=128$, $\tau=h^2$).}
\label{fig:admm_linear_residual}
\end{figure}

From the FFT spectrum of $\frac1\tau\mathbf{A}+\mathbf{L}$ the quantities $\mu_f$
and $L_f$ are computed as in \eqref{eq:mu_L_f}, with
$\rho_{\mathrm{opt}}=\sqrt{L_f\mu_f}$ and $C_{\mathrm{opt}}$ from
\eqref{eq:C_opt}. At the reference mesh $N=128$, with $\tau=h^2$,
one finds $\rho_{\mathrm{opt}}\approx65.0$.
Figure~\ref{fig:admm_linear_residual} shows $r_k$ at $\rho=\rho_{\mathrm{opt}}$:
the residual exhibits clear linear decay, with
$C_{\mathrm{num}}\approx0.871$, close to $C_{\mathrm{opt}}\approx0.865$.

\begin{figure}[!t]
\centering
\includegraphics[width=0.95\linewidth]{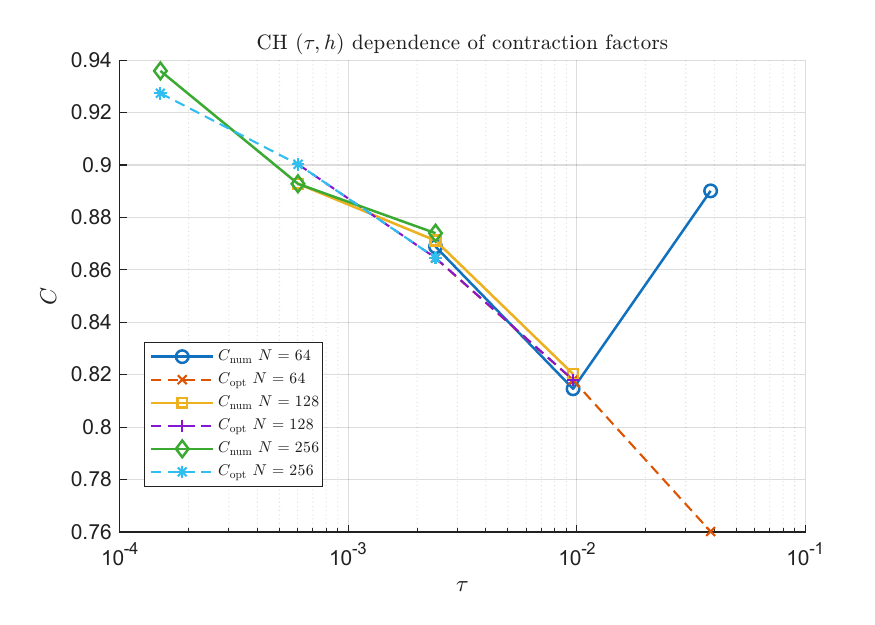}
\caption{Linear convergence rate test. Contraction factors versus~$\tau$ and~$h$
($\rho=\rho_{\mathrm{opt}}$). The factors stay away from~$1$ as the mesh is refined.}
\label{fig:admm_linear_tau_h}
\end{figure}

Figure~\ref{fig:admm_linear_tau_h} and Table~\ref{tab:admm_linear_rate} collect
the $(h,\tau)$ dependence with $\rho=\rho_{\mathrm{opt}}$. With
$\tau\sim h^2$, both factors stay away from~$1$
under mesh refinement, in agreement with Proposition~\ref{prop:rate_CH}. Modest
discrepancies are consistent with Lemma~\ref{lem:residual_vs_E}: the fit
uses $r_k$ rather than the squared ADMM error $E^{(k)}$ of
Definition~\ref{def:error_Ek}.

\begin{table}[!t]
\centering
\caption{Linear convergence rate test. Empirical and theoretical contraction
factors at $\rho=\rho_{\mathrm{opt}}$ (selected $(h,\tau)$).}
\label{tab:admm_linear_rate}
\begin{tabular}{ccccc}
\hline
$h$ & $\tau$ & $\rho_{\mathrm{opt}}$ & $C_{\mathrm{num}}$ & $C_{\mathrm{opt}}$ \\
\hline
$2\pi/64$  & $h^{2}$  & $65.13$ & $0.869$ & $0.864$ \\
$2\pi/128$ & $h^{2}$  & $65.04$ & $0.871$ & $0.865$ \\
$2\pi/256$ & $h^{2}$  & $65.03$ & $0.874$ & $0.865$ \\
\hline
\end{tabular}
\end{table}

\subsection{Temporal convergence test}
\label{subsec:temporal_conv}

\begin{figure}[!t]
    \centering
    \includegraphics[width=0.72\linewidth]{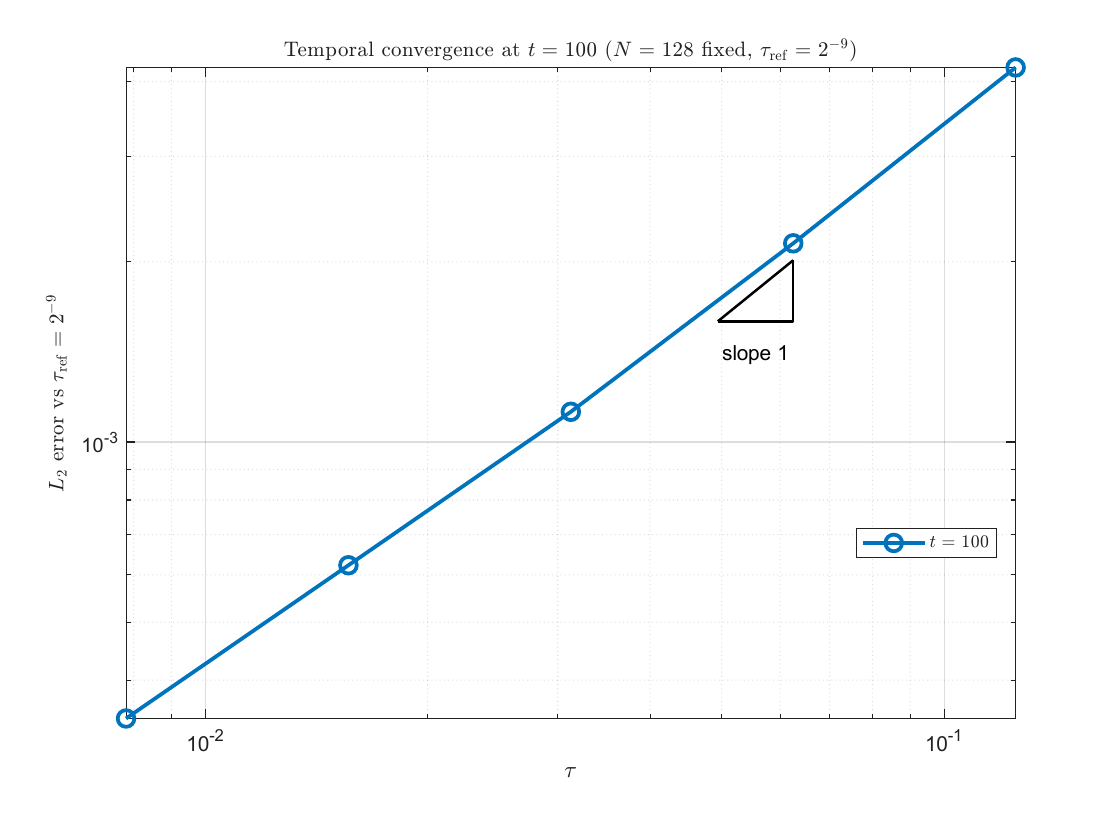}
\caption{Temporal convergence test. Relative $L^2$ error at $t=100$ versus
$\tau$.}
\label{fig:convergence_error_runtime}
\end{figure}

We next verify first-order temporal accuracy. The
domain is $\Omega=(0,L)$ with $L=2\pi$, the mesh is fixed at $N=128$, and the
parameters are
\begin{equation}
    \epsilon=0.25,\qquad \theta=0.3,\qquad \theta_0=1,\qquad T=280,
\end{equation}
with the same initial data \eqref{eq:admm_linear_init}. The time step is
refined as $\tau=2^{-\ell}$ for $\ell=3,\dots,7$, with $\rho=1$. A reference
solution on the same mesh is generated with $\tau_{\mathrm{ref}}=2^{-9}$ and
$\gamma=10^{-8}$, so that the algebraic residual is negligible relative to the
temporal truncation error. At $t=100$, the relative $L^2$ error decreases by
nearly a factor of two each time $\tau$ is halved
(Table~\ref{tab:convergence_summary} and
Figure~\ref{fig:convergence_error_runtime}), confirming first-order accuracy
in time.

\begin{table}[!t]
\centering
\caption{Temporal convergence test. Relative $L^2$ error at $t=100$ versus
$\tau$.}
\label{tab:convergence_summary}
\begin{tabular}{cccc}
\hline
$\ell$ & $\tau$ & $N_t$ & $\mathrm{err}_{100}$ \\
\hline
3 & $2^{-3}$   & 2240  & $4.22\times 10^{-3}$ \\
4 & $2^{-4}$   & 4480  & $2.15\times 10^{-3}$ \\
5 & $2^{-5}$   & 8960  & $1.12\times 10^{-3}$ \\
6 & $2^{-6}$   & 17920 & $6.22\times 10^{-4}$ \\
7 & $2^{-7}$   & 35840 & $3.45\times 10^{-4}$ \\
\hline
\end{tabular}
\end{table}

\subsection{Two-dimensional ternary coarsening}
\label{subsec:coarsening2d}

The scheme is run on $\Omega=(0,2\pi)^2$, with
\begin{equation}
    \epsilon=0.1,\qquad \theta=0.3,\qquad \theta_0=1,
\end{equation}
mesh $N=512$, time step $\tau=0.25$, final time $T=512$, penalty
$\rho=1$, and $\gamma=10^{-6}$. The initial data are
\begin{equation}
\label{eq:ternary_init}
    u_m^0
    =
    \tfrac13+a^{(m)}_{i,j},
    \qquad m=1,2,3,\quad i,j\in\{1,\ldots,N\},
\end{equation}
where $a^{(1)}$ and $a^{(2)}$ are independent uniform draws on $[-0.1,0.1]$
with spatial means removed, and $a^{(3)}=-(a^{(1)}+a^{(2)})$, so that
$\sum_m u_m^0=1$ and each component has average $1/3$.

\begin{figure}[!t]
    \centering
    \includegraphics[width=0.95\linewidth]{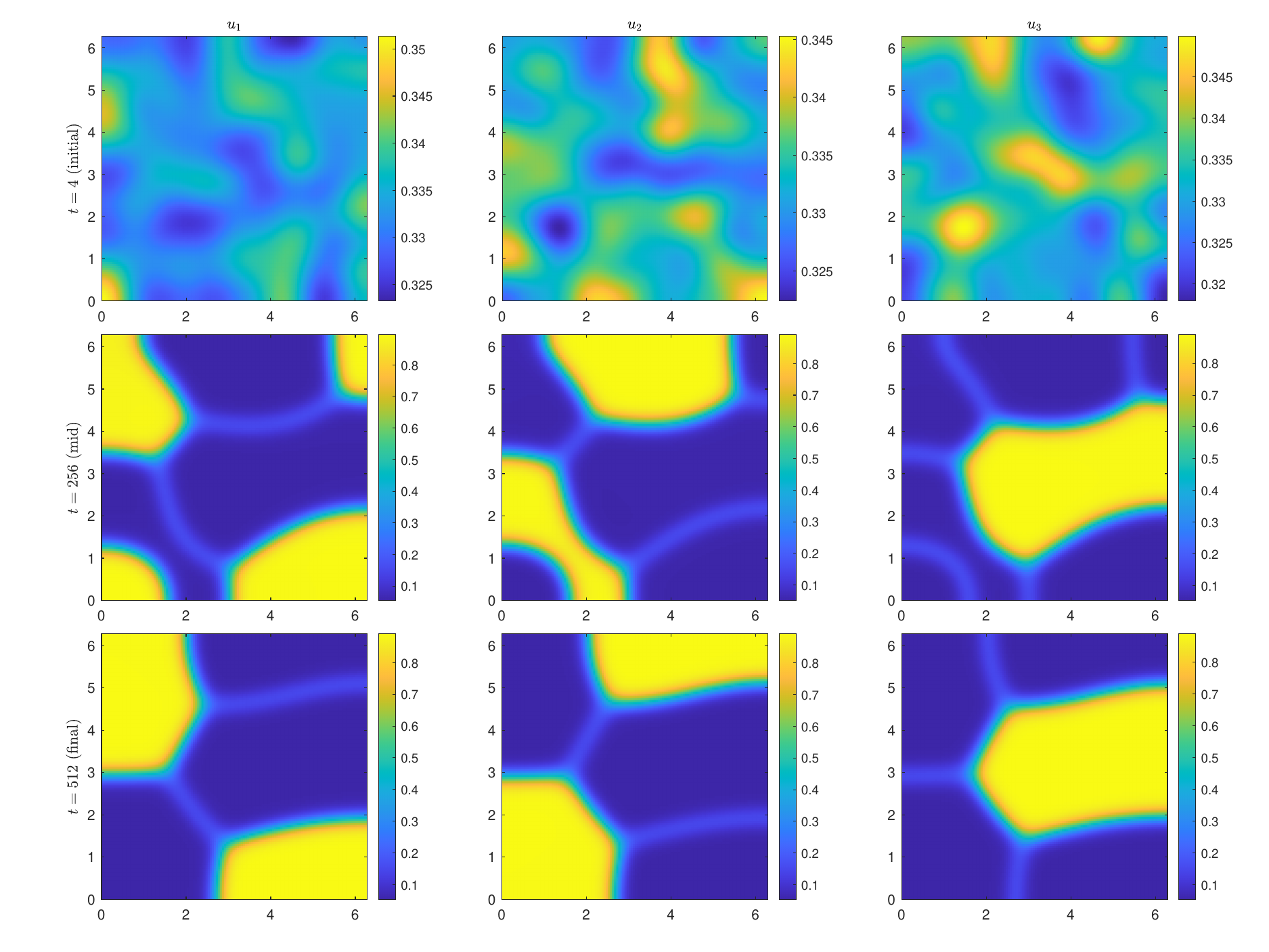}
\caption{Two-dimensional ternary coarsening. Snapshots of $u_1$,
$u_2$, and $u_3$ at $t=16,32,64,128,256,512$ ($\tau=0.25$).}
\label{fig:coarsening2d_fields}
\end{figure}

The discrete energy decreases monotonically. At the final step,
$r_k\approx8.22\times10^{-7}$ after $k=16$ iterations, and the global minimum
is about $0.0539$. All components remain in $(0,1)$.
Figure~\ref{fig:coarsening2d_fields} shows $u_1$, $u_2$, and
$u_3$ at $t=16,32,64,128,256,512$: the components separate into bulk phases
joined by diffuse interfaces whose topology evolves under mass conservation.

\subsection{Near-singular stress test}
\label{subsec:near_singular_ch}

The preceding coarsening examples keep global minima of order $10^{-2}$ and
do not stress the logarithmic barrier. A two-dimensional ternary test
with a stronger singularity is therefore considered,
\begin{equation}
    \epsilon=0.1,\qquad \theta=0.08,\qquad \theta_0=1.5,
\end{equation}
on $\Omega=(0,2\pi)^2$ with $N=64$, $\tau=0.05$, $T=1$,
$\rho=\rho_{\mathrm{opt}}\approx4.23$, and $\gamma=10^{-9}$. The short horizon
and moderate mesh suffice to drive minima to order $10^{-9}$ without truncation;
longer near-singular runs are left for subsequent work. The initial data are
independent uniform draws on $[-0.2,0.2]$ about the uniform state
$1/3$, projected onto the simplex. No exterior regularization of
the logarithm is used.

\begin{figure}[!t]
    \centering
    \includegraphics[width=0.95\linewidth]{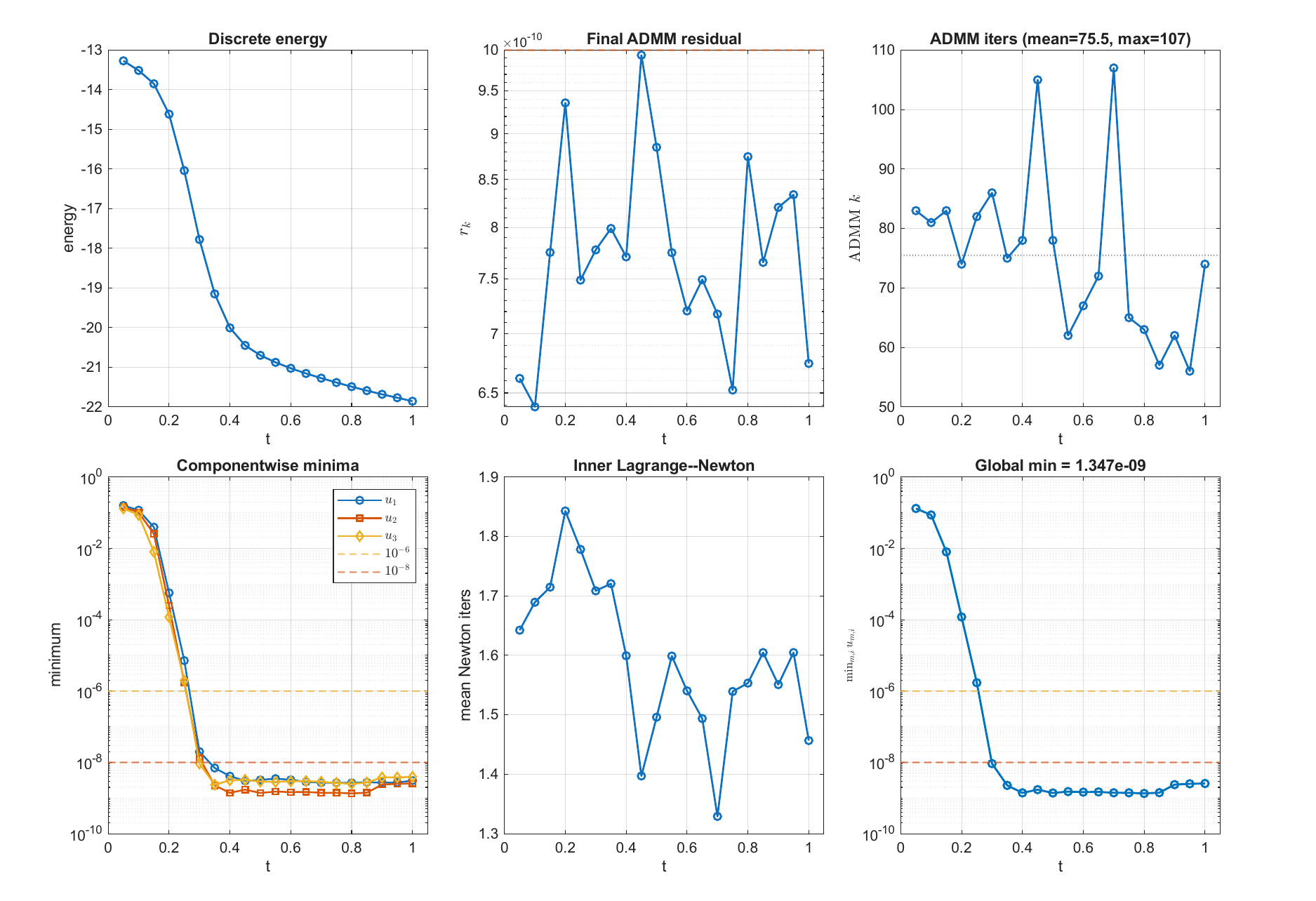}
\caption{Near-singular stress test. Energy, ADMM residual, iteration counts,
and componentwise minima.}
\label{fig:near_singular_diagnostics}
\end{figure}

The global minimum reaches about $1.35\times10^{-9}$; the thresholds
$10^{-6}$ and $10^{-8}$ are first crossed at $t=0.3$. Mean and maximal ADMM
iteration counts are about $75.5$ and $107$, and the terminal residual
satisfies $r_k\approx6.75\times10^{-10}$. All accepted iterates remain in the
open simplex.
Figure~\ref{fig:near_singular_diagnostics} records the energy, residual,
iteration counts, and componentwise minima: after an early transient the
minima plateau near $10^{-9}$ while the outer tolerance continues to be met.
Mean Newton iterations per grid point stay below two.

\subsection{Three-dimensional ternary coarsening}
\label{subsec:coarsening3d}

As a three-dimensional illustration, the scheme is run on
$\Omega=(0,L)^3$ with $L=64$,
\begin{equation}
    \epsilon=\sqrt{0.5},\qquad \theta=0.3,\qquad \theta_0=1,\qquad T=2000,
\end{equation}
mesh $N=64$, time step $\tau=1$, penalty $\rho=1$, and $\gamma=10^{-5}$. The
initial data are
\begin{equation}
    u_1^0=m_1+r_{i,j,\ell},\quad
    u_2^0=m_2+\hat{r}_{i,j,\ell},\quad
    u_3^0=1-u_1^0-u_2^0,
    \qquad i,j,\ell\in\{1,\ldots,N\},
\end{equation}
with independent uniform draws on $[-0.05,0.05]$ and averages
$m_1=m_2=1/4$.

\begin{figure}[!t]
    \centering
    \includegraphics[width=0.33\linewidth]{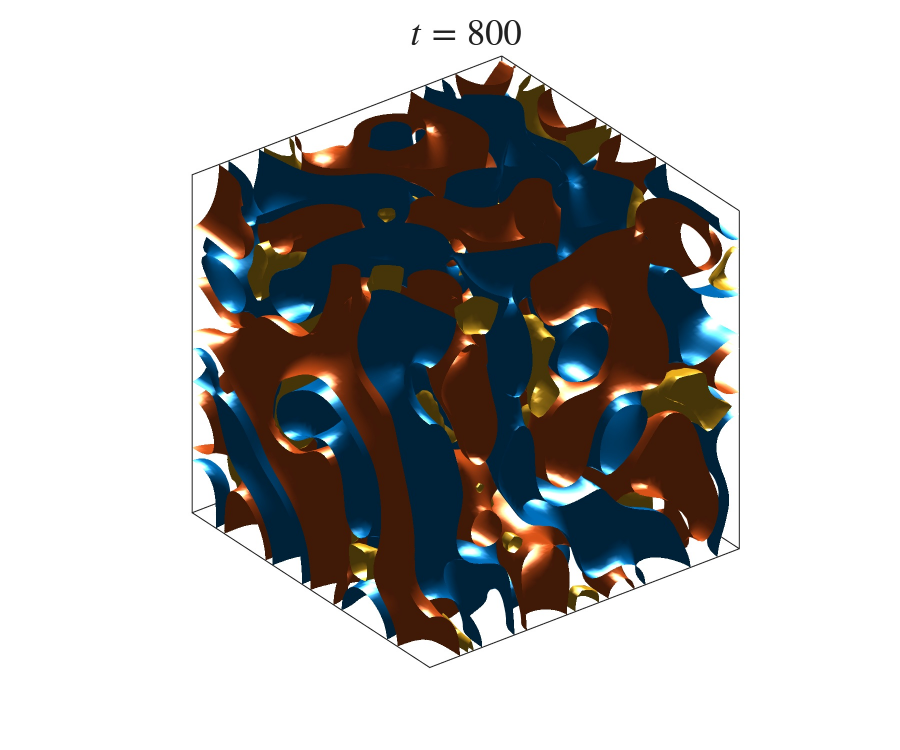}%
    \includegraphics[width=0.33\linewidth]{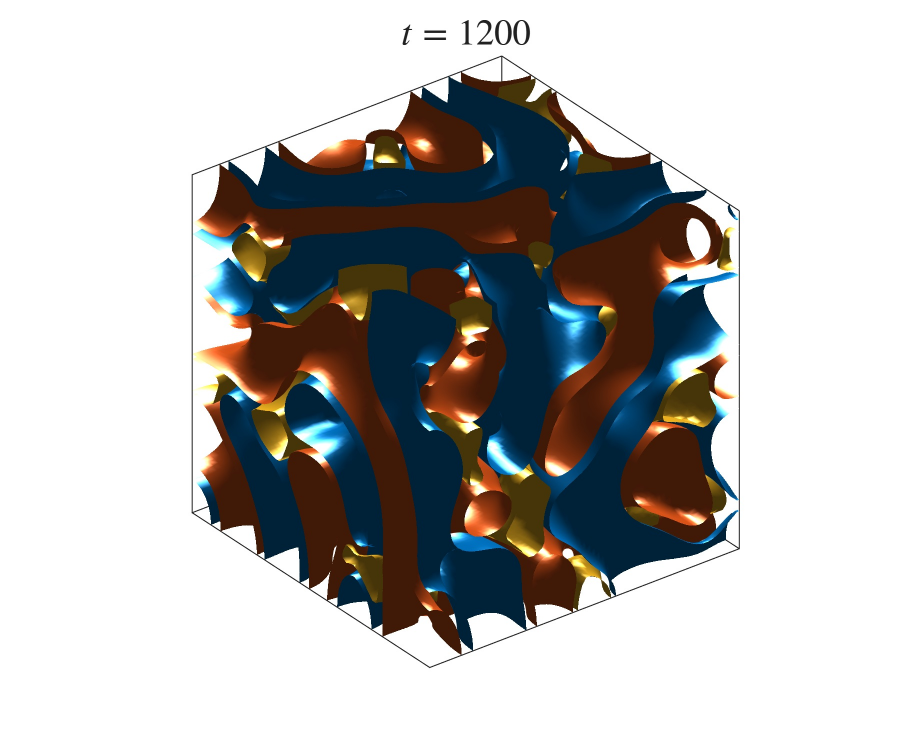}%
    \includegraphics[width=0.33\linewidth]{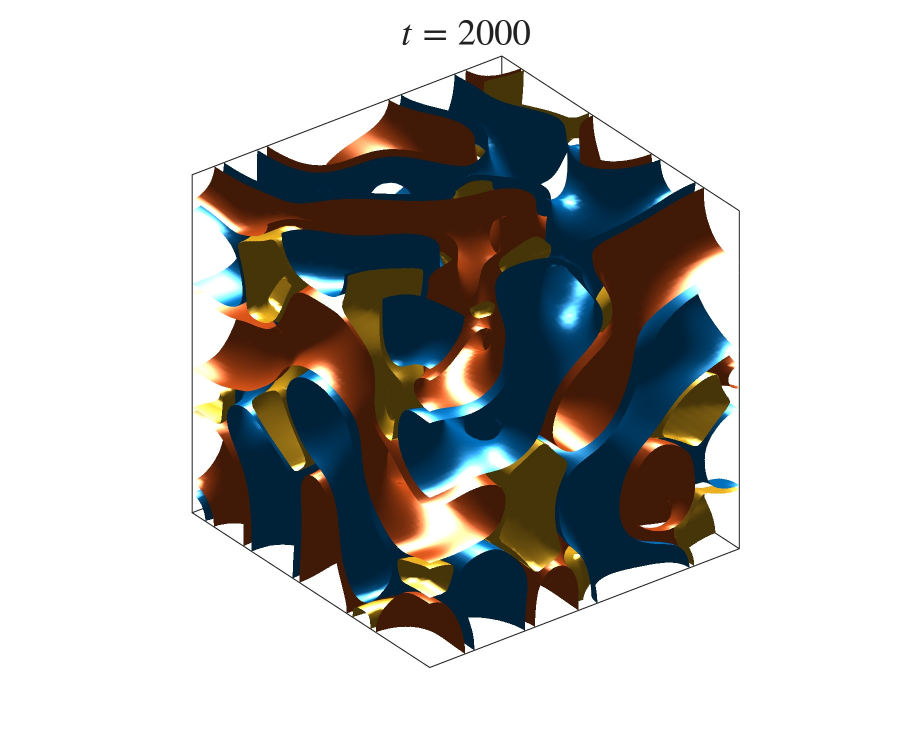}
\caption{Three-dimensional ternary coarsening. Interfaces with
$m_1=m_2=1/4$ at $t=800,1200,2000$.}
\label{fig:coarsening3d_m14}
\end{figure}

\begin{figure}[!t]
    \centering
    \includegraphics[width=0.48\linewidth]{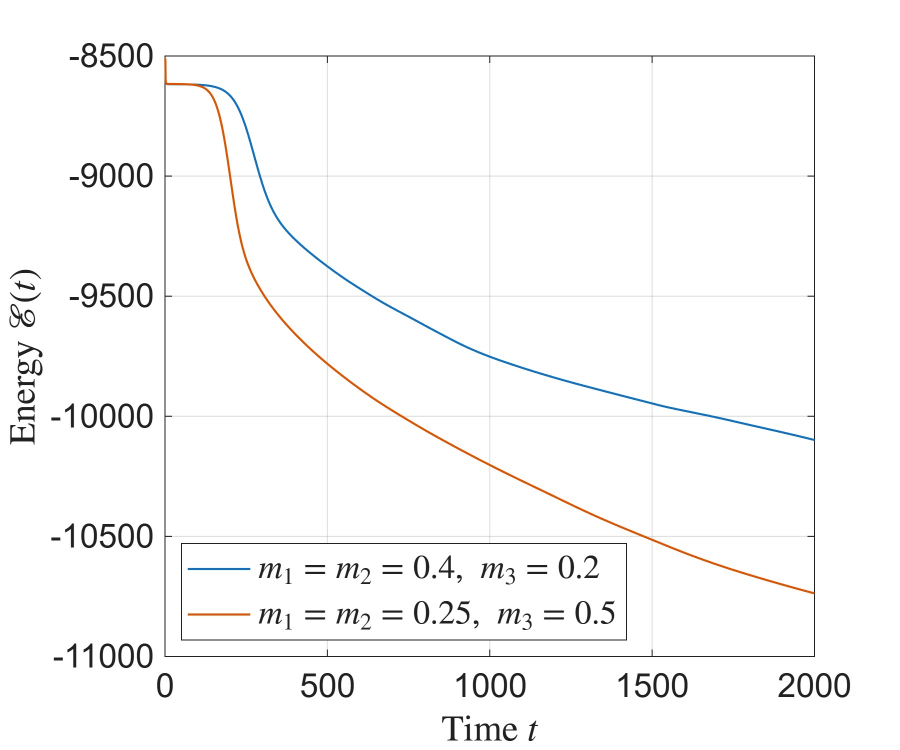}%
    \hfill
    \includegraphics[width=0.48\linewidth]{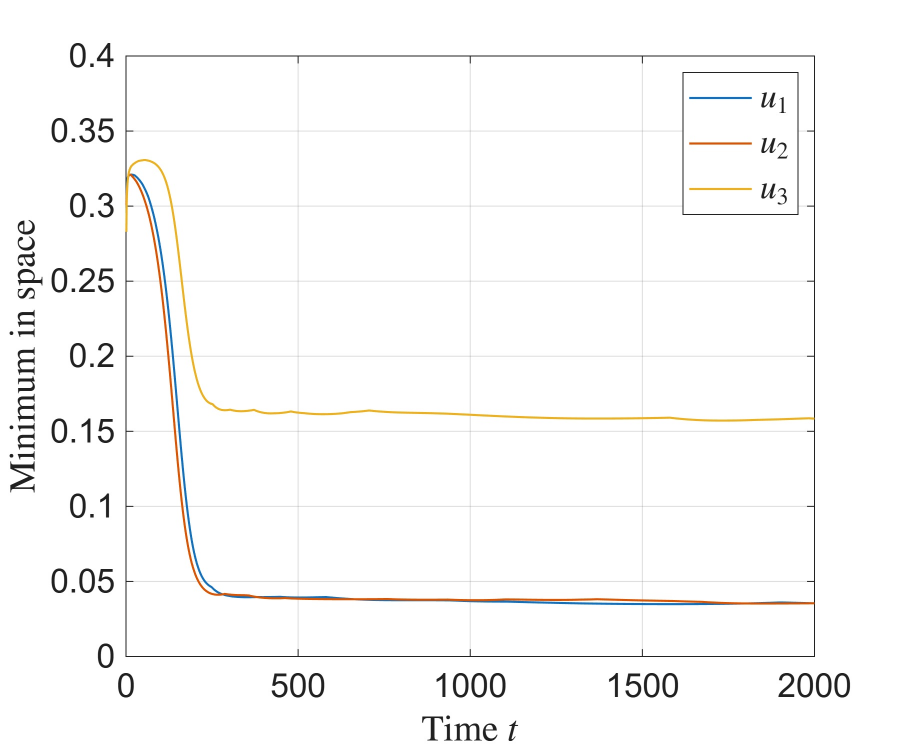}
\caption{Three-dimensional ternary coarsening. Energy history and
componentwise minima for $m_1=m_2=1/4$.}
\label{fig:coarsening3d_diagnostics}
\end{figure}

At the final time, $r_k\approx9.95\times10^{-6}$ after $k=23$ iterations, the
discrete energy is about $-1.07\times10^{4}$, and the global minimum is about
$0.0355$. All components remain in $(0,1)$.
Figure~\ref{fig:coarsening3d_m14} shows interfaces (isosurfaces of the majority
component) at $t=800,1200,2000$: the third component, with volume fraction
$1/2$, dominates the long-time morphology.
Figure~\ref{fig:coarsening3d_diagnostics} records the monotone energy decay and
strictly positive componentwise minima.

\subsection{$M$-scalability}
\label{subsec:m_scalability}

A two-dimensional cost-versus-$M$ study supports the $\mathcal{O}(M)$ local
Newton claim. The parameters are
\begin{equation}
    \epsilon=0.1,\qquad \theta=0.3,\qquad \theta_0=1,
\end{equation}
with $\Omega=(0,2\pi)^2$, $N=512$, $\tau=1$, $\rho=1$, and $\gamma=10^{-4}$.
The sweep covers $M=2,\dots,10$. The initial data are equal averages $1/M$ with
independent uniform draws on $[-0.05,0.05]$.
Integration runs only to $T=4$: under the present $(\theta,\theta_0)$, equal
mixtures become spinodally inactive for larger $M$ at long times, which would
make long-horizon wall times incomparable across $M$.

\begin{figure}[!t]
    \centering
    \includegraphics[width=0.48\linewidth]{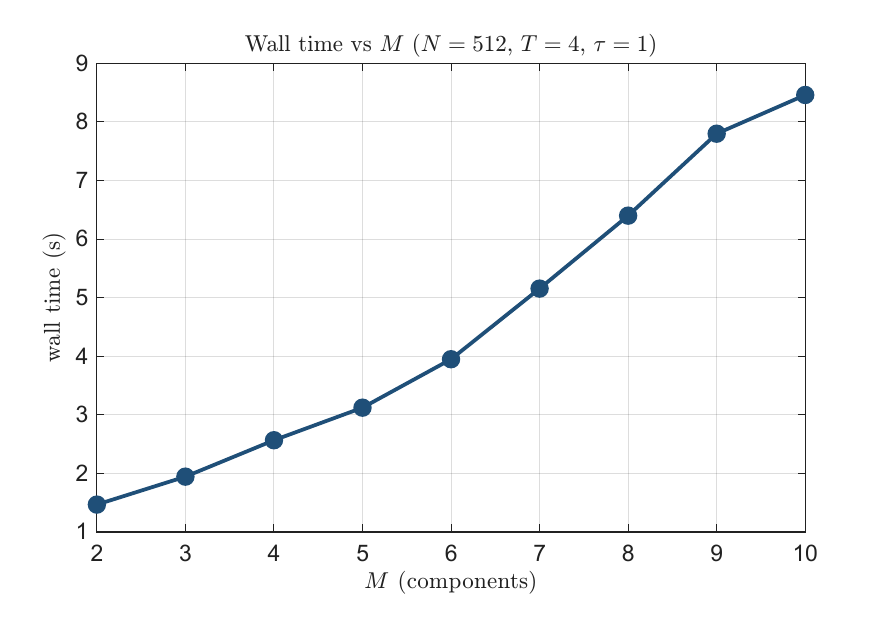}%
    \hfill
    \includegraphics[width=0.48\linewidth]{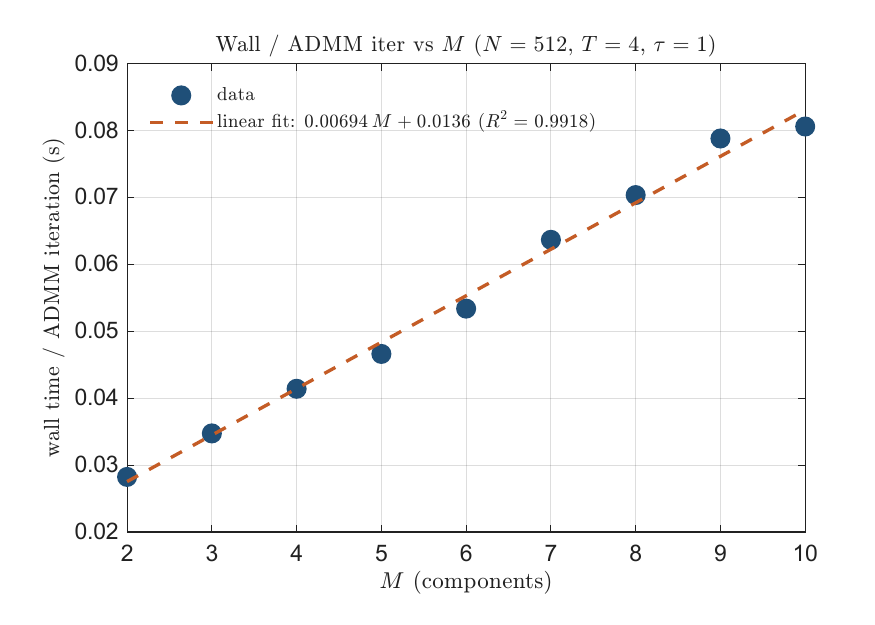}
\caption{$M$-scalability. Left: wall-clock time versus $M$. Right: wall time
per ADMM iteration versus $M$, with a linear fit ($R^2\approx0.99$).}
\label{fig:m_scalability_wall}
\end{figure}

Table~\ref{tab:m_scalability} reports wall-clock time, mean ADMM iterations
per step, and mean Newton iterations per grid point. Mean Newton counts remain
near two for all $M$, so the local linear-algebra cost per Newton step scales
essentially as $\mathcal{O}(M)$. The outer ADMM iteration count grows only
mildly (from $13$ at $M=2$ to about $26$ at $M=10$).
Figure~\ref{fig:m_scalability_wall} shows that the total wall time increases
with $M$, while the wall time per ADMM iteration grows approximately linearly
in $M$ ($R^2\approx0.99$ for a least-squares fit over $M=2,\dots,10$). These
trends are consistent with $M$ Fourier updates together with an
$\mathcal{O}(M)$ arrowhead solve at each grid point. A whole time step is not
claimed to be strictly linear in $M$, since the outer iteration count also
depends on $M$.

\begin{table}[!t]
\centering
\caption{$M$-scalability. Early-time window $T=4$ with $\tau=1$, $N=512$,
$\gamma=10^{-4}$.}
\label{tab:m_scalability}
\begin{tabular}{cccc}
\hline
$M$ & wall/s & mean ADMM $k$ & mean Newton / point \\
\hline
$2$  & $1.468$ & $13.0$ & $1.97$ \\
$3$  & $1.944$ & $14.0$ & $1.98$ \\
$4$  & $2.566$ & $15.5$ & $1.99$ \\
$5$  & $3.122$ & $16.8$ & $2.01$ \\
$6$  & $3.948$ & $18.5$ & $2.00$ \\
$7$  & $5.154$ & $20.3$ & $1.98$ \\
$8$  & $6.399$ & $22.8$ & $1.95$ \\
$9$  & $7.798$ & $24.8$ & $1.92$ \\
$10$ & $8.458$ & $26.3$ & $1.91$ \\
\hline
\end{tabular}
\end{table}

\section{Concluding remarks}
\label{sec:conclusion}

An ADMM solver has been developed for the first-order convex-splitting
discretization of structurally symmetric multi-component Flory--Huggins
Cahn--Hilliard equations. The splitting decouples Fourier-invertible linear
updates from a pointwise simplex proximal for the logarithmic entropy, at local
linear-algebra cost $\mathcal{O}(M)$ per Newton step. Accepted local iterates
remain in the open simplex without truncation or exterior regularization.
On a fixed mesh, strong convexity of the discrete linear block yields global
ADMM convergence and a linear rate for every time step size. Energy
stability of the exact convex-splitting update holds unconditionally.
Numerical experiments confirm the predicted rates, first-order temporal
accuracy, positivity in two and three dimensions, near-singular behavior, and
scalability with the number of components.

The present study is restricted to periodic finite-difference discretizations
and first-order time stepping. The $\mathcal{O}(M)$ local algebra is specific
to the structurally symmetric class; a dense Newton step remains available for
small $M$ (Remark~\ref{rem:nonsymmetric_local}). Degenerate mobility and
coupling to incompressible flow change the linear block. In both cases the
logarithmic simplex proximal treated here would remain the local step. Both
are left open. A second-order time discretization
is a further direction.

\section*{Acknowledgment}

The work of Ruo Li was partially supported by the National Natural Science Foundation of China (Grant No. 12288101). The work of Xin Liu was supported in part by the National Natural Science Foundation of China (Nos. 12125108, 12631014, and 12288201). The work of Zhonghua Qiao was supported in part by the NSFC/RGC Joint Research Scheme: N\_PolyU5145/24 and Hong Kong Research Grants Council GRF grant: 15305624.

\bibliographystyle{amsplain}
\bibliography{article.bib}


\end{document}